\documentclass[12pt,a4paper]{article}
\usepackage[T1]{fontenc}
\usepackage{lmodern}
\usepackage[margin=28mm,top=25mm,bottom=26mm,headheight=14pt]{geometry}
\usepackage{amsmath,amssymb,amsthm,mathtools}
\usepackage{microtype}
\usepackage[unicode,hidelinks,bookmarksnumbered]{hyperref}
\hypersetup{pdftitle={The Krzy\.z problem of order two and the joint coefficient body in the quaternionic ball},pdfauthor={Guangbin Ren and Xin Zhao},
pdfkeywords={Slice regular functions; Krzy\.z problem; coefficient body; Blaschke products}}
\newcommand{\HH}{\mathbb H}
\newcommand{\B}{\mathbb B}
\newcommand{\R}{\mathbb R}
\newcommand{\E}{\mathbb E}
\newcommand{\av}[1]{\left\langle #1\right\rangle}
\newcommand{\norm}[1]{\lVert #1\rVert}
\renewcommand{\Re}{\operatorname{Re}}
\renewcommand{\Im}{\operatorname{Im}}
\DeclareMathOperator{\sinc}{sinc}
\newcommand{\DOI}[1]{\href{https://doi.org/#1}{\nolinkurl{#1}}}
\newtheorem{theorem}{Theorem}[section]
\newtheorem{corollary}[theorem]{Corollary}
\newtheorem{proposition}[theorem]{Proposition}
\newtheorem{lemma}[theorem]{Lemma}
\theoremstyle{definition}

\theoremstyle{remark}

\numberwithin{equation}{section}
\allowdisplaybreaks[2]
\begin{document}
\begin{center}
{\fontsize{18}{22}\selectfont\bfseries The Krzy\.z problem of order two and the\\[3pt]
joint coefficient body in the quaternionic ball\par}
\medskip
{\large Guangbin Ren\textsuperscript{1} and Xin Zhao\textsuperscript{2}\par}
\smallskip
{\small
\textsuperscript{1}Department of Mathematics, University of Science and Technology of China, Hefei, China\\
\href{mailto:rengb@ustc.edu.cn}{\texttt{rengb@ustc.edu.cn}}\qquad
\href{https://orcid.org/0000-0003-2490-4234}{ORCID~\texttt{0000-0003-2490-4234}}\\[3pt]
\textsuperscript{2}School of Mathematics and Data Science, Jiangnan University, Wuxi, China\\
\href{mailto:zx130781@mail.ustc.edu.cn}{\texttt{zx130781@mail.ustc.edu.cn}}\qquad
\href{https://orcid.org/0000-0002-4950-3261}{ORCID~\texttt{0000-0002-4950-3261}}\par}
\end{center}

\begin{abstract}
For zero-free holomorphic self-maps of the disk, equality in the
sharp bound $|a_2|\le 2/e$ for the second coefficient forces $a_1=0$.
For zero-free slice regular self-maps of the quaternionic unit ball,
Ren and Zhao determined the sharp bound under $a_1=0$. It already
exceeds $2/e$ at $a_0=e^{-1}$. We find the sharp bound and all
extremals for each $a_0=e^{-L}$, $L>0$. Every maximizer has $a_1\ne0$.
In an ordered product representation, $a_1=0$ closes a path.
Opening an optimal circle increases the already positive $|\Im a_2|$
to first order through a gain in area, while $\Re a_2$ changes only
to second order.
Thus the maximum strictly increases for every $L$ when $a_1$ is free.
For $0<L<3$ every maximizer satisfies $a_1a_2\ne a_2a_1$.
For $L\ge3$ all coefficients of each maximizer lie in one complex slice.
The global maximum is $0.79180861568\ldots$. After normalization
to $a_0>0$, all global maximizers fall in the first case.
For each $a_0=e^{-L}$ we determine the joint range of $(a_1,a_2)$
and all functions realizing boundary pairs. Every nonempty range
of $a_2$ at fixed $a_1$ is star-shaped. It is nonconvex precisely
for nonreal $a_1$ with $|a_1|<2Le^{-L}$.
\end{abstract}

\noindent{\small\textit{Keywords.} Slice regular functions; Krzy\.z problem;
coefficient body; Blaschke products\par}
\noindent{\small\textit{2020 Mathematics Subject Classification.}
Primary 30G35. Secondary 30C80, 30J10, 53C17.\par}

\section{Introduction}\label{sec:intro}

The Krzy\.z problem~\cite{Krzyz2001,Proceedings} asks whether every
zero-free holomorphic self-map $\sum_{j\ge0} a_j z^j$ of the disk
satisfies $|a_n|\le2/e$ for all $n\ge1$.
For $n=2$ the bound is sharp and equality forces $a_1=0$
by the estimates of Hummel, Scheinberg and Zalcman~\cite{HSZ}.
On the quaternionic ball, even the restriction $a_1=0$ allows
$|a_2|>2/e$ by a result of Ren and Zhao~\cite{RZ}. We find that
\emph{every} maximizer of $|a_2|$ has $a_1\ne0$. This holds even
when the constant term is prescribed.

On the disk, Mart\'in, Sawyer, Uriarte-Tuero and Vukoti\'c~\cite{MSUV}
related the lower coefficients to the constant term in every order.
For a global maximizer of $|a_n|$, $n\ge2$,
they proved that $a_1=\cdots=a_{n-1}=0$ if and only if $|a_n|=2|a_0|$.
Recent preprints by Mira~\cite{Mira} and Zhang~\cite{Zhang} report
proofs of the bound and its equality cases in every order on the disk.

Let $\B\coloneqq\{q\in\HH:|q|<1\}$. Denote by $\mathcal Z$ the class
of left slice regular functions with right coefficients
\begin{equation}\label{eq:class}
 h(q)=\sum_{j=0}^{\infty}q^ja_j,\qquad 0<|h(q)|<1\quad(q\in\B).
\end{equation}
On the ball we use the power series description of slice regularity
\cite{GentiliStruppa}. In particular $a_2$ is half the second slice
derivative at zero. Right multiplication by $\overline{a_0}/|a_0|$
makes the constant term positive without changing any coefficient
modulus. Write
\[
 \beta\coloneqq e^{-L},\qquad L>0,\qquad
 \mathcal Z_\beta\coloneqq\{h\in\mathcal Z:h(0)=\beta\}.
\]
For this class use the normalization
\begin{equation}\label{eq:normalize}
 U\coloneqq-\frac{a_1}{2\beta L},\qquad W\coloneqq\frac{a_2}{2\beta L}.
\end{equation}
Ren and Zhao~\cite{RZ} obtained the ball $|U|\le1$ and determined its
boundary functions. Two restrictions give explicit bounds for $W$,
\begin{equation}\label{eq:benchmarks}
 \begin{aligned}
 \max\{|W|:\text{all coefficients belong to one complex slice}\}
      &=\max\{1,|L-1|\},\\
 \max\{|W|:U=0\}&=\sqrt{1+L^2/\pi^2}.
 \end{aligned}
\end{equation}
The first bound is the disk estimate of Gal'perin~\cite{Galperin}.
Hummel, Scheinberg and Zalcman~\cite{HSZ} determined the entire
disk of second coefficients for each prescribed first coefficient.
The second bound is due to Ren and Zhao~\cite{RZ}. In their Koebe
problem the maps start with a quadratic term. Moving an omitted value
of modulus $\beta$ to zero gives $h(q)=\beta+O(q^2)$. They determined
the whole fiber at $U=0$ and the multiplicities on its boundary.
Already at $L=1$ this gives
\[
 \max_{\substack{h\in\mathcal Z_{e^{-1}}\\ a_1=0}} |a_2|
 =\frac2e\sqrt{1+\pi^{-2}}>\frac2e .
\]

For fixed $a_0=e^{-L}$ write $B(L)$ for the supremum of $|a_2|$
and $B_0(L)$ for the corresponding supremum with $a_1=0$.
In the ordered products of Ren and Zhao the first coefficient
records the displacement of a path. The condition $a_1=0$ closes
the path. What happens if we open a circle attaining the second
bound in \eqref{eq:benchmarks}? Consider the unit-speed arc
\[
 Y_x'(t)=J\cos(2xt)+IJ\sin(2xt),\qquad 0\le t\le1,\quad 0<x\le\pi ,
\]
where $I,J$ are orthogonal imaginary units and $Y_x(0)=0$.
Write $\mathcal A_x$ for twice the signed area enclosed by the arc
and its chord, oriented by $J,IJ$. Taking $Y_x'$ as the direction
in the product gives (Section~\ref{sec:arcs})
\[
 U=Y_x(1),\qquad W=1-L|U|^2+2L\mathcal A_x I .
\]
As $x$ decreases from $\pi$, the area increases to first order,
whereas $|U|^2$ changes only to second order. At $L=5/2$ the semicircle
$x=\pi/2$ exceeds both bounds in \eqref{eq:benchmarks} since
\[
 W=1-\frac{10}{\pi^2}+\frac{5}{\pi}I,\qquad
 |W|\ge\frac5\pi>\frac32>\sqrt{1+\frac{25}{4\pi^2}} .
\]

For this arc, let $g_L(x)$ be the projection of $W$ onto $-\cos x+I\sin x$,
taking a straight segment at $x=0$. For $0<x<\pi$ the turn $2x$
cancels the squared chord in the projection estimate for arbitrary
paths. With $U$ free the sharp projection bound is
$\max\{1,|L-1|,g_L(x)\}$ (Section~\ref{sec:sharp}).
Since $g_L(0)=L-1$ and $g_L(\pi)=1$, it suffices to maximize $g_L$.
\begin{theorem}\label{thm:sharp}
Among zero-free slice regular self-maps of the quaternionic unit
ball with $a_0=e^{-L}$,
$L>0$, the sharp bound for the second coefficient is
\[
 \max |a_2|=B(L)=2Le^{-L}g_L(x_L),\qquad
 g_L(x)\coloneqq L\sinc x-\cos x .
\]
Here $\sinc x=\sin(x)/x$ with $\sinc 0=1$, and $x_L$ is the unique
maximizer of $g_L$ on $[0,\pi]$.
For every $L>0$,
\[
 B(L)>B_0(L)=\max_{a_1=0}|a_2|=2Le^{-L}\sqrt{1+L^2/\pi^2}.
\]
For the extremals, expand products and exponentials in the commuting
variable $\zeta$ and read $\sum\zeta^j a_j$ as $\sum q^j a_j$. Put
\[
 G_v(\zeta)\coloneqq(1+\zeta v)(1-\zeta v)^{-1}\quad (|v|=1),\qquad
 (U,W)=\frac{(-a_1,a_2)}{2Le^{-L}} .
\]
\begin{enumerate}
\item[(i)] If $0<L<3$, then $x=x_L$ is the unique solution of
\begin{equation}\label{eq:ell}
 \ell(x)\coloneqq\frac{x^2\sin x}{\sin x-x\cos x}=L,\qquad 0<x<\pi .
\end{equation}
The extremals are
\begin{equation}\label{eq:extremals}
 h=\exp(-LG_J+xI)\exp(-xI),\qquad I^2=J^2=-1,\quad I\perp J .
\end{equation}
Their coefficients satisfy
\[
 U=\sinc(x)(J\cos x+IJ\sin x),\qquad
 W=g_L(x)(-\cos x+I\sin x).
\]
\item[(ii)] If $L\ge3$, then $x_L=0$. The extremals are
\[
 h=\exp(-LG_v),\qquad |v|=1,\qquad U=v,\quad W=(L-1)v^2 .
\]
\end{enumerate}
In both cases $(a_1,a_2)$ determines the extremal function uniquely.
\end{theorem}

The arc in (i) turns through $2x_L$. The semicircle exceeds both
bounds at $L=5/2$ but is optimal only at $L=\pi^2/4$ by \eqref{eq:ell}.
For $0<L<3$ the maximum exceeds both endpoint values $1,L-1$ and
hence the one-slice bound. More precisely, with $a_0=e^{-L}$,
the nonzero vectors $U$ and $\Im W$ are perpendicular, so
$a_1a_2\ne a_2a_1$. The extremal first coefficients form a sphere
in $\Im\HH$. For $L\ge3$ they fill the boundary of the first-coefficient
ball and each extremal has all its coefficients in one slice.
The one-slice problem itself changes at $L=2$.

\begin{corollary}\label{cor:global}
For zero-free slice regular self-maps of the quaternionic unit ball,
\[
 K_2^{\HH}\coloneqq\max |a_2|=2L_*e^{-L_*}\left(L_*\frac{\sin x_*}{x_*}-\cos x_*\right)\simeq0.7918086157 .
\]
Here $x_*\in(\pi/2,\pi)$ and $L_*$ are uniquely determined by
\[
 x_*^2-2+x_*\cot x_*+\frac{\sin(2x_*)}{2x_*}=0,\qquad
 L_*=\frac{x_*^2\sin x_*}{\sin x_*-x_*\cos x_*}\simeq1.1997398251 .
\]
Every extremal has $|a_0|=e^{-L_*}$ and $a_1\ne0$.
In the commuting variable $\zeta$ of Theorem~\ref{thm:sharp},
the extremals are exactly
\[
 h=\exp\!\left(-L_*\frac{1+\zeta J}{1-\zeta J}+x_*I\right)e^{-x_*I}u,
 \qquad I^2=J^2=-1,\quad I\perp J,\quad |u|=1 .
\]
\end{corollary}

Since $B_0(L)$ tends to zero at both ends of $(0,\infty)$, it
attains its maximum. Theorem~\ref{thm:sharp} at that value of $L$
gives $\max_{L>0}B_0(L)<K_2^\HH$.

The product approximation of Ren and Zhao~\cite{RZ} via Schur
interpolation~\cite{Bolotnikov} allows $a_1\ne0$. Their commutators
give the area. Retaining the displacement adds $LU^2$ to $W$.
For $0<x<\pi$ the squared chord contributes with coefficients
$L\cos x$ from this term and $-L\sin x\cot x$ from the area
estimate~\cite{BGG,Li} for a turn of $2x$. A remainder identifies
the extremals.

Which second coefficients occur with a given first coefficient?
Consider the joint coefficient body and its normalized fibers
\begin{equation}\label{eq:body}
 \begin{aligned}
 \mathcal C_\beta&\coloneqq\{(a_1,a_2):h\in\mathcal Z_\beta\},\\
 \mathcal W_L(U)&\coloneqq
 \{W\in\HH:(-2\beta L U,2\beta L W)\in\mathcal C_\beta\}.
 \end{aligned}
\end{equation}
Fix the first coefficient of a maximizer in Theorem~\ref{thm:sharp}.
For $L\ge3$ it determines the function. For $0<L<3$ it gives
a nonreal $U$ with $|U|<1$. In this fiber, maximizing $|W|$ gives
a circle with attainable center $1-L|U|^2$. Maximizing $\Re W$ and then
the component of $\Im W$ along $\Im U$ gives a different circle.
Its center satisfies every linear bound on the fiber but is unattainable.
This second phenomenon occurs for every nonreal $U$ with $|U|<1$.
\begin{theorem}\label{thm:fibres}
For zero-free slice regular self-maps of the quaternionic ball
with $a_0=\beta=e^{-L}$, $L>0$, the range of $a_2$ at fixed $a_1$
is nonempty exactly when $|a_1|\le2\beta L$. Each nonempty range
is star-shaped about
\[
 2\beta L\bigl((L-1)U^2+1-|U|^2\bigr),\qquad U=-a_1/(2\beta L).
\]
It is nonconvex exactly when $a_1\notin\R$ and $|a_1|<2\beta L$.
A pair is interior to the joint body $\mathcal C_\beta$ in $\HH^2$
if and only if $a_2$ is interior in $\HH$ to its range at $a_1$.
Membership reduces to finitely many one-variable root problems
and exact real comparisons. For every attainable pair we construct
a realizing function.
\end{theorem}

At fixed $U$ the gap from the largest $\Re W$ is twice the variance
of the real part of the direction. We fix that real part and minimize
the energy of the imaginary part under a constraint coupling vector
area and covariance. The energy bound alone cannot enforce unit
length pointwise. Rotation cancels the dependence on the real
fluctuation beyond its variance. The same minimizing parameters
therefore allow a new choice of at most two real values giving
constant length. Two unit directions at each time supply any shortfall.

At zero variance the minimum is a squared Carnot--Carath\'eodory
distance on the free step-two group with three generators. Known
formulas~\cite{Li,LiMaoZhang} then give the circle with missing center.
Positive variance leads after rescaling to Bao's Riemannian
distance~\cite{Bao}. When the energy is exhausted, the same rotation
makes the generators commute in a moving frame. Each minimizing
tuple determines one function regardless of the order of the two values.
On the rest of the boundary a continuum of functions realizes each pair.

Sections~\ref{sec:representation}--\ref{sec:sharp} prove the sharp bound.
Sections~\ref{sec:joint} and~\ref{sec:energy} give the energy criterion.
Section~\ref{sec:boundary} proves star-shapedness by shrinking a path
and adding a straight segment, classifies the boundary functions and
compares the two circles. Section~\ref{sec:finite} gives the finite test.
\section{An ordered representation of zero-free functions}\label{sec:representation}

Reversing two factors in a product can change the second coefficient
while leaving the first unchanged. To recover the functions themselves
we will need to keep track of this order even in limits of products.

Identify $\Im\HH$ with oriented Euclidean three-space, so that
$pq=-p\cdot q+p\times q$ for $p,q\in\Im\HH$.
We also use the dot for the real Euclidean inner product on $\HH$.
In a limit of products, the direction can oscillate on arbitrarily
short time intervals. We retain its distribution at each time,
since the generator $G_V$ is nonlinear in $V$.
Write $V=c+p$ for the variable on $S^3=\{v\in\HH:|v|=1\}$,
with $c$ real and $p$ purely imaginary.

\begin{theorem}\label{thm:representation}
Fix $L>0$ and $\beta=e^{-L}$. Throughout, we multiply series in
the commuting variable $\zeta$ and read $\sum\zeta^j a_j$ as
$\sum q^j a_j$. The zero-free slice regular self-maps of $\B$
with constant term $\beta$ are
precisely the terminal values $h=H(1)$ of the equations
\begin{equation}\label{eq:ode}
 \frac{dH}{dt}=-L H\,\E_t G_V,\qquad H(0)=1,\qquad
 G_v(\zeta)=(1+\zeta v)(1-\zeta v)^{-1},
\end{equation}
as $(\nu_t)_{0\le t\le1}$ ranges over measurable families of probability
measures on $S^3$. Here
\[
 \E_t F\coloneqq\int_{S^3} F(t,V)\,d\nu_t(V),\qquad
 \av{F}\coloneqq\int_0^1\E_t F\,dt .
\]
For each $|\zeta|<1$ the solution is absolutely continuous in $t$
and the equation holds almost everywhere. Write
\[
 p_*(t)\coloneqq\E_t\Im V,\qquad Y(t)\coloneqq\int_0^t p_*(s)\,ds .
\]
The same family gives the coefficients of $h$ in the normalization \eqref{eq:normalize},
\begin{equation}\label{eq:coefficients}
 U=-\frac{a_1}{2\beta L}=\av{V},\qquad
 W=\frac{a_2}{2\beta L}=LU^2-\av{V^2}+2L\int_0^1Y(t)\times p_*(t)\,dt .
\end{equation}
\end{theorem}

A measurable direction $V(t)$ corresponds to the point mass at $V(t)$.
The path with velocity $\E_t V$ starting at zero has displacement $U$
and imaginary projection $Y$. We use the subscript $*$ on a velocity
for its conditional mean.
The area uses only $p_*$, whereas $\av{V^2}$ averages the squares
of the directions before any cancellation can occur in their mean. For example, let $J,K$ be
orthogonal imaginary units with $JK=I$. Taking first $J$, then $K$,
each for half a unit of time, gives
\[
 U=\frac{J+K}{2},\qquad W=1-\frac L2+\frac L2 I .
\]
In the reverse order only the sign of the last term changes.
By contrast, equal probabilities on $J$ and $-J$ at every time give a
stationary path but $\av{V^2}=-1$, hence $U=0$ and $W=1$.
We prove Theorem~\ref{thm:representation} below by passing from
finite products to \eqref{eq:ode}.

\subsection{The two singular values}
We recall the matrix description used in~\cite{RZ}. The relation
between sphere extrema and singular values follows from the twistor
representation of Gentili, Salamon and Stoppato~\cite{GSS} and is
explicit in Hu and Luan~\cite{HL}. Choose imaginary units
$i,j$ with $ij=-ji$. For $A,B\in\mathbb C_i\coloneqq\R+i\R$ set
\[
 \chi(A+Bj)\coloneqq
 \begin{pmatrix} A&B\\ -\overline B&\overline A\end{pmatrix},
 \qquad M_h(\zeta)\coloneqq\sum_{k\ge0}\zeta^k\chi(a_k).
\]
The identity $jA=\overline A j$ makes $\chi$ a real algebra homomorphism
with $\chi(\overline v)=\chi(v)^*$. Products of the matrices thus represent
convolutions of the right coefficients. On replacing $h(q)$ by $h(rq)$,
$0<r<1$, the series has absolutely summable coefficients and
this is the Wiener algebra representation of Alpay, Colombo,
Kimsey and Sabadini~\cite{ACKS}.

At $\zeta=x+iy$ write $M_h=\chi(P)+i\chi(Q)$ by separating the real
and imaginary parts of the powers of $\zeta$. For every imaginary unit $J$,
\[
 h(x+Jy)=P+JQ,\qquad
 |P+JQ|^2=|P|^2+|Q|^2+2J\cdot\Im(P\overline Q).
\]
In $M_h M_h^*$ the term added to $(|P|^2+|Q|^2)I_2$ is
$i\chi(Q\overline P-P\overline Q)$. It has trace zero and its square is
$4|\Im(P\overline Q)|^2 I_2$. Thus the two singular values are the
maximum and minimum of $|h|$ on this sphere. In particular,
\eqref{eq:class} is equivalent to
\begin{equation}\label{eq:matrix}
 \norm{M_h(\zeta)}_{\rm op}<1,\qquad \det M_h(\zeta)\ne0
 \qquad (|\zeta|<1).
\end{equation}

The determinant is the restriction of the symmetrization of $h$
to $\mathbb C_i$, so the second condition is the spherical zero
criterion of Gentili and Stoppato~\cite{GSt}.
The same calculation for differences identifies local uniform
convergence on the ball with local uniform convergence of the matrices.

\subsection{From Blaschke products to the ordered equation}
The following special case of the approximation in~\cite{RZ} will
let us assign each factor an interval of time. The constant term
fixes the total length. Zero-freeness makes the longest interval
shrink to zero.

\begin{lemma}\label{lem:small}
For $h\in\mathcal Z_\beta$ there are finite products, indexed by $N$,
matching $a_0,\ldots,a_{N-1}$, of the form
\begin{equation}\label{eq:product}
 \prod_{\ell=1}^{k_N} C_{d_\ell,v_\ell}(\zeta),\qquad
 C_{d,v}(\zeta)\coloneqq
 (e^{-d}-\zeta v)(1-e^{-d}\zeta v)^{-1},
 \quad d_\ell>0,\quad |v_\ell|=1 .
\end{equation}
They satisfy $\sum_\ell d_\ell=L$ and $\max_\ell d_\ell\to0$.
\end{lemma}

\begin{proof}
Use the finite Blaschke product chosen in
Bolotnikov~\cite[proof of Theorem~4.10]{Bolotnikov}.
His left evaluation is $\sum q^j a_j$, so \eqref{eq:class} puts our
series in his Schur class. The product agrees with $h$ through
degree $N-1$ and consists of a left unit followed by factors
$(\zeta-b)(1-\zeta\bar b)^{-1}$. Since $\beta>0$, each $b$ is nonzero.
Writing $b=e^{-d}\bar v$ and using the normalization of Alpay,
Colombo and Sabadini~\cite{ACS} for $C_{d,v}$, we have
\[
 (\zeta-b)(1-\zeta\bar b)^{-1}=-C_{d,v}(\zeta)\,\bar v,\qquad
 u C_{d,v}=C_{d,uv\bar u}\,u \quad (|u|=1).
\]
Move the units to the right in this order. At zero the product is
$e^{-\sum_\ell d_\ell}$ times the final unit, so the unit is $1$
and $\sum_\ell d_\ell=L$.

Finally the products converge locally uniformly to $M_h$ in the
matrix representation by contractivity and coefficient agreement.
Every factor contributes determinant zeros of modulus $e^{-d_\ell}$,
with no cancellation in the disk. By~\eqref{eq:matrix} these zeros
eventually leave each compact subdisk. This proves the last assertion.
\end{proof}

\subsection{Proof of the ordered representation}
A small factor agrees to first order with the evolution for a
constant direction. This leads to a multiplicative integral as in
Potapov's factorization theory~\cite{Potapov,Roos}. In the general
matrix representation the positive matrix increments need not be
paired. Here, for nonreal $v$, the spectral projections of $\chi(v)$
at conjugate eigenvalues enter the same generator.

\begin{proof}[Proof of Theorem~\ref{thm:representation}]
Work in the matrix representation and fix $|\zeta|\le r<1$.
We identify the series in \eqref{eq:ode} with their matrices.
Since $\chi(v)$ is unitary, the norm of $G_v$ is at most
$M_r\coloneqq(1+r)/(1-r)$. Successive integration in \eqref{eq:ode}
therefore gives a unique solution, analytic in $\zeta$ with
coefficients in $\chi(\HH)$.

First take an arbitrary family $(\nu_t)$. To verify both inequalities
in \eqref{eq:class}, put $A(t)\coloneqq\E_t G_V$ and write
$\Re A\coloneqq(A+A^*)/2$. Diagonalizing $\chi(v)$ and applying the scalar
Cayley transform to its eigenvalues gives
\[
 M_r^{-1}I_2\le\Re A(t)\le M_r I_2,\qquad
 (HH^*)'=-2LH(\Re A)H^* .
\]
Integrating the resulting inequalities on each fixed vector gives
\[
 e^{-2LM_r}I_2\le H(1)H(1)^*\le e^{-2L/M_r}I_2 .
\]
Thus \eqref{eq:matrix} holds, and evaluation at $\zeta=0$ gives
$h(0)=e^{-L}$.

Conversely, take the products of Lemma~\ref{lem:small} for a given
$h\in\mathcal Z_\beta$. Uniformly in $v$ we have
\[
 C_{d,v}=1-dG_v+O_r(d^2)=\exp(-dG_v)+O_r(d^2).
\]
Use consecutive intervals of lengths $d_\ell/L$ and put $V=v_\ell$
on the corresponding intervals. Equation~\eqref{eq:ode} for this
direction has terminal value $\prod_\ell\exp(-d_\ell G_{v_\ell})$.
The factors and the exponentials are contractive. Telescoping
bounds the error by $O_r(\sum_\ell d_\ell^2)$, which tends to zero
since $\sum_\ell d_\ell^2\le L\max_\ell d_\ell$.

To pass to the limit without changing the order, regard the directions
as probability measures on $[0,1]\times S^3$ with time marginal $dt$.
By weak compactness choose a subsequence converging to a measure
$dt\,d\nu_t$ with the same marginal. We use this subsequence for
all $\zeta$. For a continuous
function of $(t,V)$, weak convergence implies convergence of its
integrals over $[0,u]\times S^3$ uniformly in $u$. Indeed, the endpoints
have zero mass and the integrals are equi-Lipschitz in $u$. For fixed
$\zeta$ the solutions of
\eqref{eq:ode} are uniformly bounded
and equicontinuous in time. Along any uniformly convergent subsequence
we can first replace $H$ in the integral on the right by its limit.
We may then apply the preceding convergence to the continuous product
of that limit with $G_V$. Uniqueness identifies the limiting solution.
The convergence at time one is locally uniform in $\zeta$ by the
uniform bounds on compact disks and analyticity.

Thus the limiting family $(\nu_t)$ represents $h$.

To compute the coefficients, set $M(t)\coloneqq\E_t V$ and compare
powers of $\zeta$ in $e^{Lt}H$. The first coefficient at time $t$ is
$-2L\int_0^t M(s)\,ds$. The second coefficient at time one is
\[
 -2L\av{V^2}+4L^2\int_{0<s<t<1}M(s)M(t)\,ds\,dt .
\]
Adding the integral with the two factors reversed gives the square
of the displacement. Subtracting it introduces the commutator
\[
 M(s)M(t)-M(t)M(s)=2p_*(s)\times p_*(t).
\]
Consequently
\[
 2\int_{s<t}M(s)M(t)\,ds\,dt
 =U^2+2\int_0^1Y(t)\times p_*(t)\,dt .
\]
Dividing the second coefficient of $e^L h$ by $2L$ gives
\eqref{eq:coefficients}.
\end{proof}

This splitting of a second iterated integral into displacement and
area is familiar from the theory of path signatures
\cite{PfefferSeigalSturmfels}. The diagonal term $-\av{V^2}$ here
comes from the generator itself.

Weak compactness and the continuity just proved imply compactness
of $\mathcal Z_\beta$ for locally uniform convergence. We also recover
the first-coefficient result of Ren and Zhao~\cite{RZ}.

\begin{corollary}\label{cor:first}
For zero-free slice regular self-maps of $\B$ with $a_0=\beta=e^{-L}$,
$L>0$, the range of $U=-a_1/(2\beta L)$ is $\overline{\B}$.
For $|U|=1$ there is just one such map with this $a_1$, namely
$h=\exp(-LG_U)$ as in \eqref{eq:ode}, and $a_2=2\beta L(L-1)U^2$.
\end{corollary}
\begin{proof}
The mean of unit vectors has norm at most one. At equality,
$\av{|V-U|^2}=1-|U|^2=0$, so~\eqref{eq:ode} has a constant generator.
Conversely each constant direction gives such a function. The real
dilations $h(rq)$, $0\le r\le1$, give the remaining first coefficients.
\end{proof}

\section{From closed curves to circular arcs}\label{sec:arcs}

If all coefficients lie in one fixed complex slice, the possible
values of $W$ at fixed $U$ form a disk. In the full quaternionic class at $U=0$, the imaginary path
closes and a circle attains
the sharp bound for $|W|$. We open this circle to improve the bound
and compare arbitrary paths with arcs of a prescribed turning angle.

\subsection{Coefficients in one slice}
Fix an imaginary unit $I$ and suppose that $a_j\in\mathbb C_I$ for every
$j$. Taking $i=I$ in Section~\ref{sec:representation} gives a diagonal
matrix $M_h$. Its entries are the restriction of $h$ to the disk in
$\mathbb C_I$ and its conjugate reflection. Thus by \eqref{eq:matrix}
the strict inequalities $0<|h|<1$ on that disk suffice for the same
inequalities on $\B$.

We recall the coefficient disk of Hummel, Scheinberg and
Zalcman~\cite{HSZ} in the normalization~\eqref{eq:normalize}.
On the disk choose the logarithm of $h$ with value $-L$ at zero.
Since $-\log h$ has positive real part, we may write
\[
 h=\exp\left(-L\frac{1+\omega}{1-\omega}\right),\qquad
 \omega(\zeta)=u\zeta+v\zeta^2+\cdots,\qquad |\omega|<1.
\]
Comparing coefficients and applying Schwarz--Pick to $\omega(\zeta)/\zeta$
when this quotient is nonconstant, we obtain
\[
 U=u,\qquad W=(L-1)u^2-v,\qquad |u|\le1,\quad |v|\le1-|u|^2.
\]
Conversely, if $|u|<1$, set $\gamma\coloneqq v/(1-|u|^2)$ and take
$\omega(\zeta)\coloneqq\zeta(u+\gamma\zeta)/(1+\bar u\gamma\zeta)$.
For $|u|=1$ take $\omega(\zeta)\coloneqq u\zeta$. Hence the exact fiber
in this class is
\begin{equation}\label{eq:scalar}
 W\in\mathbb C_I,\qquad |W-(L-1)U^2|\le1-|U|^2
 \qquad (U\in\mathbb C_I,\ |U|\le1).
\end{equation}
At $|U|=r$ the largest modulus is $1+(|L-1|-1)r^2$.
This recovers the bound $\max\{1,|L-1|\}$ of
Gal'perin~\cite{Galperin} (see also~\cite{HSZ}).
The maximizing radius is $0$ for $0<L<2$ and $1$ for $L>2$.
At $L=2$ every radius occurs. Indeed, taking $u=r$ and
$v=r^2-1$ gives $W=1$ for every $0\le r\le1$.
Stupin~\cite{Stupin} gives coefficient bounds on ranges of $L$
depending on the order. In order two the two ranges meet at $L=2$.

After restoring the factor $2Le^{-L}$ the largest value over all $L$
is $2/e$, attained only at $L=1$ and $U=0$. Indeed, for $L>2$, set
$y\coloneqq L-1$. The Taylor bound gives
\[
 e^y-y-y^2>1-\tfrac12 y^2+\tfrac16 y^3
 =\tfrac13+\tfrac16(y-2)^2(y+1)>0.
\]

\subsection{The fiber at zero}
We use the Fourier method of Hurwitz~\cite{Hurwitz}, keeping the
original time parameter. For a square-integrable velocity $u$ in an
oriented Euclidean plane, let
\[
 y(t)\coloneqq\int_0^t u(\tau)\,d\tau,\qquad
 \mathcal A(u)\coloneqq\int_0^1\det(y(t),u(t))\,dt.
\]
This is twice the signed area obtained by closing the curve with its
chord, since the segment from $y(1)$ to the origin contributes zero.
Write $R$ for the positive rotation by $\pi/2$ in this plane.

\begin{lemma}\label{lem:closed}
Identify the oriented plane with $\mathbb C$. If $u$ has mean zero
and Fourier coefficients $\gamma_k$ in the basis $e^{2\pi i kt}$, then
\[
 \mathcal A(u)=\sum_{k\ne0}\frac{|\gamma_k|^2}{2\pi k}
 \le\frac{1}{2\pi}\int_0^1|u(t)|^2\,dt.
\]
Equality holds precisely for $u(t)=e^{2\pi tR}w$ with $w$ constant.
\end{lemma}

\begin{proof}
The nonconstant Fourier coefficients of $y$ are $\gamma_k/(2\pi i k)$.
Apply Parseval's identity to $\Im\int_0^1\overline y\,u\,dt$.
Only the frequency $k=1$ can contribute to equality.
\end{proof}

The sharp bound of Ren and Zhao~\cite{RZ} for $a_1=0$ reads
\begin{equation}\label{eq:closedbound}
 \frac{B_0(L)}{2Le^{-L}}=\max_{U=0}|W|
 =\sqrt{1+L^2/\pi^2}.
\end{equation}
To see the role of closure, project $W$ onto an arbitrary unit
quaternion $\xi=r+sI$, where $s\ge0$ and $I$ is an imaginary unit.
In $V=c+p$ write $p=bI+v$ with $v\perp I$ and orient the plane
$I^\perp$ in $\Im\HH$ by $\det(v,w)=I\cdot(v\times w)$.
Put $v_*(t)\coloneqq\E_t v$ and $E\coloneqq\av{|v|^2}$.
Since $U=0$, the velocity $v_*$ has mean zero. Using
\eqref{eq:coefficients} and Lemma~\ref{lem:closed}, we get
\begin{align*}
 W\cdot\xi
 &= -\av{r(c^2-b^2)+2scb}+rE+2Ls\mathcal A(v_*)\\
 &\le 1-E+(r+sL/\pi)E
 \le \sqrt{1+L^2/\pi^2}.
\end{align*}
Here $|(c^2-b^2,2cb)|=c^2+b^2$ and $\int_0^1|v_*|^2\le E$.
If $J$ is any imaginary unit orthogonal to $I$ and $K\coloneqq IJ$,
the choice $V(t)=J\cos(2\pi t)+K\sin(2\pi t)$ gives
$U=0$ and $W=1+(L/\pi)I$, proving \eqref{eq:closedbound}.

\subsection{Opening the circle}
Keep unit speed but allow the direction to turn through an angle
$\theta$ with $0<\theta\le2\pi$. The choice
\[
 V(t)\coloneqq J\cos(\theta t)+K\sin(\theta t)
\]
gives a function in $\mathcal Z_\beta$ by Theorem~\ref{thm:representation}.
Integration yields
\begin{equation}\label{eq:arcvalues}
 \begin{aligned}
 U&=\sinc(\theta/2)\bigl(J\cos(\theta/2)+K\sin(\theta/2)\bigr),\\
 \mathcal A(V)&=\frac{\theta-\sin\theta}{\theta^2},\qquad
 W=1-L|U|^2+2L\mathcal A(V)I .
 \end{aligned}
\end{equation}
At $\theta=2\pi$ this is the circle attaining \eqref{eq:closedbound}.
At $\theta=\pi$ we get $U=2K/\pi$ and $\mathcal A(V)=1/\pi$,
giving the semicircle comparison at $L=5/2$ in the introduction.

To improve on the full circle for any fixed $L>0$, take
$\theta=2\pi-\varepsilon$. By \eqref{eq:arcvalues},
\[
 \mathcal A(V)=\frac1{2\pi}+\frac{\varepsilon}{2\pi^2}
                  +O(\varepsilon^2),\qquad
 |U|^2=O(\varepsilon^2).
\]
The real part of $W$ therefore changes only to second order,
whereas its imaginary part increases in modulus to first order. Thus
\[
 |W|^2=1+\frac{L^2}{\pi^2}
       +\frac{2L^2}{\pi^3}\varepsilon+O_L(\varepsilon^2).
\]
This proves $B(L)>B_0(L)$ for each $L>0$. To bound $B(L)$ from
above we will choose the turning angle to suit the projection of $W$.
We compare paths with the same displacement so that the difference
of their velocities has mean zero and Lemma~\ref{lem:closed} applies. With the turning angle already fixed,
we allow the speed of the arc to vary to match the chord.

Without the remainder, \eqref{eq:chord} below follows from the
Heisenberg distance formula of Beals, Gaveau and Greiner~\cite{BGG}
or from Li's estimate for step-two groups~\cite{Li}.
In the latter normalization, with $x=\theta/2$, horizontal
displacement of norm $d$ and central coordinate $\mathcal A(u)/2$,
the lower bound for the squared distance is
$d^2x\cot x+2x\mathcal A(u)$. We include the remainder to identify
the velocities giving equality.

\begin{lemma}\label{lem:arc}
Let $u\in L^2([0,1],\R^2)$ and $0<\theta<2\pi$. There is a unique
velocity $u_0(t)=e^{\theta tR}w$ with the same integral as $u$.
With $d\coloneqq|\int_0^1u(t)\,dt|$, one has
\begin{equation}\label{eq:chord}
 \frac{\norm{u}_2^2}{\theta}-\mathcal A(u)
 -\frac{d^2}{2}\cot\frac{\theta}{2}
 \ \ge\
 \left(\frac1\theta-\frac1{2\pi}\right)\norm{u-u_0}_2^2 .
\end{equation}
In particular, the left side vanishes precisely when $u=u_0$ a.e.
\end{lemma}

\begin{proof}
The prescribed integral determines $w$ uniquely since
\[
 \int_0^1 e^{\theta tR}\,dt=\sinc(\theta/2)e^{(\theta/2)R}
\]
is invertible. For the resulting $u_0$,
\[
 d=|w|\sinc(\theta/2),\qquad
 \mathcal A(u_0)=|w|^2\frac{\theta-\sin\theta}{\theta^2}.
\]
Thus the left side of \eqref{eq:chord} vanishes at $u_0$.
Set $\delta(t)\coloneqq\int_0^t(u-u_0)$. Both endpoints of $\delta$ are zero.
The cross terms in the energy divided by $\theta$ and in the area
coincide, since $u_0'=\theta Ru_0$ and
\[
 \frac{2}{\theta}\int_0^1 u_0\cdot\delta'\,dt
 =-2\int_0^1 Ru_0\cdot\delta\,dt
 =2\int_0^1\det(\delta,u_0)\,dt .
\]
Indeed, the two mixed area integrals are equal by integration by parts.
The left side of \eqref{eq:chord} therefore reduces to
$\norm{\delta'}_2^2/\theta-\mathcal A(\delta')$.
Lemma~\ref{lem:closed} gives the result.
\end{proof}

\section{The sharp second coefficient and all extremals}\label{sec:sharp}

The term $LU^2$ in \eqref{eq:coefficients} introduces the squared
chord of the projected path into the estimate for $W$. For a nonreal projection the angle
in Lemma~\ref{lem:arc} can be chosen to cancel this term.
For $0<L<3$ two error terms then determine the mean velocity and
the distribution of directions at equality, up to null sets.

\subsection{Choosing the angle}
Only the motion in $I^\perp$ contributes to the component of the
area along $I$. Write the unit direction as
\[
 \xi=r+sI,\qquad r=-\cos x,\qquad s=\sin x,\qquad 0\le x\le\pi .
\]
As before, write $V=c+bI+v$ with $v\in I^\perp$ and put
\[
 \eta\coloneqq\begin{pmatrix}c\\b\end{pmatrix},\qquad
 \eta_0\coloneqq\av{\eta},\qquad
 M\coloneqq\begin{pmatrix}r&s\\s&-r\end{pmatrix}.
\]
For the transverse component define
\[
 v_*(t)\coloneqq\E_t v,\qquad E\coloneqq\av{|v|^2},\qquad
 E_*\coloneqq\int_0^1|v_*(t)|^2\,dt,\qquad d\coloneqq|\av{v}|.
\]
Since $V^2\cdot\xi=\eta^TM\eta-r|v|^2$, the projection in
\eqref{eq:coefficients} splits as
\begin{equation}\label{eq:projection}
 \begin{aligned}
 W\cdot\xi
 &= (L-1)\eta_0^TM\eta_0-\av{(\eta-\eta_0)^TM(\eta-\eta_0)}\\
 &\quad +rE-Lr d^2+2Ls\mathcal A(v_*).
 \end{aligned}
\end{equation}
The first line is bounded above by
$|L-1||\eta_0|^2+\av{|\eta-\eta_0|^2}$, since $M$ is orthogonal.

Suppose $0<x<\pi$. The endpoint of the projected path is free,
so its squared length $d^2$ is unknown. In the upper bound from
Lemma~\ref{lem:arc} applied to $v_*$, its coefficient becomes
\[
 -L\bigl(r+s\cot(\theta/2)\bigr)
 =L\bigl(\cos x-\sin x\cot(\theta/2)\bigr).
\]
For $\theta=2x$ this coefficient vanishes. Since $\sinc x>0$,
the comparison velocity in Lemma~\ref{lem:arc} is given by
\[
 v_0(t)=e^{2xtR}w,\qquad
 w=\frac{e^{-xR}\av{v}}{\sinc x},\qquad \int_0^1 v_0(t)\,dt=\av{v}.
\]
The second line of \eqref{eq:projection} then satisfies
\begin{equation}\label{eq:loss}
 \begin{aligned}
 rE-Lr d^2+2Ls\mathcal A(v_*)
 &\le rE+L\frac{\sin x}{x}E_*
      -Ls\left(\frac1x-\frac1\pi\right)\norm{v_*-v_0}_2^2\\
 &= g_L(x)E-L\sinc(x)(E-E_*)\\
 &\qquad -Ls\left(\frac1x-\frac1\pi\right)\norm{v_*-v_0}_2^2 .
 \end{aligned}
\end{equation}
The first loss involves $E-E_*=\av{|v-v_*|^2}$, the variation of
$v$ at fixed time. The second measures how far the conditional mean
is from the velocity of the comparison arc. At the endpoints $x=0,\pi$,
we have $s=0$ and the same line is
\begin{equation}\label{eq:realprojections}
 rE-Lr d^2=
 \begin{cases}
   (L-1)E-L(E-d^2),& x=0,\\
   E-Ld^2,& x=\pi .
 \end{cases}
\end{equation}
Thus in every case
\begin{equation}\label{eq:projectionbound}
 \begin{aligned}
  W\cdot\xi &\le |L-1|\,|\eta_0|^2+\av{|\eta-\eta_0|^2}+g_L(x)E,\\
  1 &= |\eta_0|^2+\av{|\eta-\eta_0|^2}+E .
 \end{aligned}
\end{equation}

With the first coefficient free, we can attain each of the three
coefficients of the weights in \eqref{eq:projectionbound}. Thus for
$\xi=-\cos x+I\sin x$, $0\le x\le\pi$,
\[
 \max_{h\in\mathcal Z_\beta} W\cdot\xi
   =\max\{1,|L-1|,g_L(x)\}.
\]
Indeed, \eqref{eq:scalar} allows $U=0$, $W=\xi$. For the second value
take a constant unit direction $v$ with $(L-1)v^2=|L-1|\xi$,
using a square root in $\mathbb C_I$ if $L\ne1$.
For the third, the unit velocity
\begin{equation}\label{eq:rotation}
 V(t)\coloneqq J\cos(2xt)+IJ\sin(2xt),\qquad J\perp I,\quad J^2=-1,
\end{equation}
has $\eta=0$ and gives $W\cdot\xi=g_L(x)$. Indeed, when $0<x<\pi$
it has $v=v_*=v_0$ and realizes equality in \eqref{eq:chord}.
For $x=0,\pi$ use \eqref{eq:realprojections} with $d=1,0$,
respectively.

Since $g_L(0)=L-1$ and $g_L(\pi)=1$, maximizing over the projection
direction gives
\[
 \max_{h\in\mathcal Z_\beta}|W|=\max_{0\le x\le\pi} g_L(x).
\]
At a maximizing angle the velocity \eqref{eq:rotation} attains the
upper bound for the modulus in projection, forcing $W=g_L(x)\xi$.

\subsection{The maximizing angle and the equality cases}

\begin{proof}[Proof of Theorem~\ref{thm:sharp}]
To locate the maximizing angle, write for $0<x<\pi$
\[
 g_L'(x)=\sin x\,\bigl(1-Lf(x)\bigr),\qquad
 f(x)\coloneqq\frac{1-x\cot x}{x^2}
 =\int_0^1 u\frac{\sin(ux)}{\sin x}\,du .
\]
For $0<u<1$ the ratio in the integral has positive derivative,
since $t\cot t$ is strictly decreasing on $(0,\pi)$.
Hence $f$ increases from $1/3$ to infinity with $f'>0$.
The unique maximizing angle is therefore $x_L$, determined by
$\ell(x_L)=1/f(x_L)=L$ if $0<L<3$, and equal to zero for
$L\ge3$. This gives $B(L)=2Le^{-L}g_L(x_L)$. The strict inequality
$B(L)>B_0(L)$ was proved by opening the circle in Section~\ref{sec:arcs}.

Suppose now that $0<L<3$ and $h$ is an extremal. Use any
representation of $h$ from Theorem~\ref{thm:representation} and
take $\xi=W/|W|$. Since $g_L(x_L)>\max\{1,|L-1|\}$,
equality in \eqref{eq:projectionbound} forces $\eta=0$ almost everywhere,
$E=1$ and $x=x_L$. Both subtracted terms in \eqref{eq:loss}
must vanish. It follows that $v=v_*(t)=v_0(t)$ almost everywhere,
so $V$ is exactly of the form \eqref{eq:rotation} with $x=x_L$.

To recover the function, use the rotating frame of
Ren and Zhao~\cite{RZ} for the full circle, now with
$g(t)\coloneqq e^{xtI}$. We have
$V(t)=g(t)Jg(t)^{-1}$, so $G_{V(t)}=g(t)G_Jg(t)^{-1}$.
Equation~\eqref{eq:ode} becomes
\[
 (Hg)'=(Hg)(-LG_J+xI),\qquad
 h=\exp(-LG_J+xI)\exp(-xI).
\]
The last factor undoes the rotation at time one. Conversely,
\eqref{eq:rotation} gives this function and attains the bound.
Its normalized coefficients are
\[
 U=\sinc(x)(J\cos x+IJ\sin x),\qquad
 W=g_L(x)(-\cos x+I\sin x).
\]
The direction of $\Im W$ determines $I$, and then
$J=e^{-xI}U/\sinc(x)$. Thus the pair determines the whole function.
As $I,J$ vary, $U$ ranges over the sphere of radius $\sinc(x)$ in
$\Im\HH$, since one can take $I$ perpendicular to any prescribed
direction of $U$. In particular, $U$ and $\Im W$ are nonzero
orthogonal vectors. Thus $a_1a_2\ne a_2a_1$ in this normalization.

Finally let $L\ge3$. Now $g_L(0)=L-1>1$, so equality in
\eqref{eq:projectionbound} implies $\eta=\eta_0$ almost everywhere.
Here $x$ is the angle of $W/|W|$. It need not maximize $g_L$
when the weight $E$ vanishes. If $x>0$, then $g_L(x)<L-1$ forces
$E=0$. If $x=0$,
\eqref{eq:realprojections} gives $E=d^2$, so $v$ is constant
almost everywhere. In both cases $|U|=1$. By
Corollary~\ref{cor:first} the function is $\exp(-LG_U)$,
and every unit $U$ attains the bound since $W=(L-1)U^2$.
All coefficients then lie in a complex slice containing $U$.
This includes $L=3$.
\end{proof}

\subsection{The optimal constant term}

\begin{proof}[Proof of Corollary~\ref{cor:global}]
On $[3,\infty)$ the function $B(L)=2Le^{-L}(L-1)$ is strictly
decreasing, since $-L^2+3L-1<0$. On $(0,3)$ the maximizing angle
$x=x_L$ decreases smoothly from $\pi$ to zero. Because
$g_L'(x)=0$, differentiating $B$ gives
\[
 \frac{B'(L)}{2e^{-L}}=(1-L)g_L(x)+L\sinc(x).
\]
Put $d(x)\coloneqq\sin x-x\cos x$. Substituting
$L=x^2\sin x/d(x)$ and $g_L(x)=(x-\sin x\cos x)/d(x)$ gives
\[
 \frac{B'(L)}{2e^{-L}}
 =-\frac{x\sin x}{d(x)^2}A(x),\qquad
 A(x)\coloneqq x^2-2+x\cot x+\sinc(2x).
\]

The constant and quadratic terms of $A$ cancel at zero.
To compare the two remaining terms, write
\[
 \frac{A(x)}{x^4}
 =\frac{\sinc(2x)-1+2x^2/3}{x^4}
 -\frac{f(x)-1/3}{x^2}.
\]
For the first, use $\sinc(2x)=\int_0^1\cos(2xu)\,du$ and the identity
\[
 \frac{\cos t-1+t^2/2}{t^4}
 =\frac12\int_0^1 (1-u)u^2\sinc^2(tu/2)\,du .
\]
The identity follows by integrating $1-\cos t$ twice. Its right side
strictly decreases for $0<t<2\pi$, since $\sinc$ is positive and
strictly decreasing on $(0,\pi)$. Applying this with $t=2xu$
shows that the first term strictly decreases. For the second, two
integrations by parts give
\[
 \frac{f(x)-1/3}{x^2}
 =\frac16\int_0^1(u-u^3)\frac{\sin(ux)}{\sin x}\,du ,
\]
which strictly increases by the same comparison used for $f$.

Thus $A(x)/x^4$ is strictly decreasing on $(0,\pi)$.
Since $A(\pi/2)=\pi^2/4-2>0$ and $A(x)\to-\infty$ as $x\uparrow\pi$,
there is exactly one zero $x_*$, and it lies in $(\pi/2,\pi)$.
As $x_L$ decreases, $B'(L)$ changes from positive to negative at
$L_*=\ell(x_*)$. The formula for $B$ is continuous at $3$, so
$L_*$ is the unique global maximizer. Formula~\eqref{eq:extremals}
at $L=L_*$ and right multiplication by arbitrary unit quaternions
give all global extremals. Each has $|U|=\sinc(x_*)>0$ after
normalization.
\end{proof}

To evaluate the maximum, bracket the zero of $A$ by
\[
 2.63943494836561298<x_*<2.63943494836561299 .
\]
The signs of $A$ at the two endpoints are $+$ and $-$, respectively,
as one checks using $\sinc(2x)=\sin x\cos x/x$ and the degree
$60$ Taylor polynomials of sine and cosine at zero, with errors at
most $3^{61}/61!$. Substitution of this interval into $\ell$ and
$2\ell(x)e^{-\ell(x)}g_{\ell(x)}(x)$ gives
\[
 0.791808615686<K_2^\HH<0.791808615687 ,
\]
using the degree $50$ Taylor polynomial of $e^{-L}$ with error at
most $2^{51}/51!$.

\section{The fiber at a prescribed first coefficient}\label{sec:joint}

Fix $L>0$ and $|U|\le1$. For a nonreal $U$ in the open ball,
two successive maximizations leave a circle of values of $W$
and exclude its center. We exhibit this circle and then give
a criterion for membership in $\mathcal W_L(U)$ that keeps all
three components of $\Im W$ together.

\subsection{A circle in the boundary}

In the representation of Theorem~\ref{thm:representation}, write $V=c+p$
with $c$ real and $p$ purely imaginary. Since $c^2+|p|^2=1$, we have
$V^2=2c^2-1+2cp$. Thus $\Re W$ determines the second moment of $c$. In the imaginary
part we can separate the contribution of the means by writing
$\av{cp}=\av{c}\,\av{p}+\av{(c-\av{c})p}$. For a proposed $W$ this
leads to the coordinates
\begin{equation}\label{eq:coordinates}
\begin{gathered}
 a\coloneqq\Re U,\qquad m\coloneqq\Im U,\qquad
 C\coloneqq\tfrac12\bigl(1+L(a^2-|m|^2)-\Re W\bigr),\\
 z\coloneqq\tfrac12\Im W-(L-1)am,\qquad
 \sigma\coloneqq\sqrt{C-a^2}.
\end{gathered}
\end{equation}
Here $\sigma$ is defined only when $C\ge a^2$.
Indeed, \eqref{eq:coefficients} gives $\av{c}=a$, $\av{p}=m$ and
$\av{c^2}=C$. It follows from $|\av{p}|^2\le\av{|p|^2}=1-C$ that
a necessary condition is
\begin{equation}\label{eq:precheck}
 a^2\le C\le 1-|m|^2 .
\end{equation}
The vector $z$ is what remains of $\tfrac12\Im W$ after subtracting
the term fixed by $U$. Write $f\coloneqq c-a$ and take $L^2$ norms
over the joint probability space. Then \eqref{eq:coefficients} gives
\begin{equation}\label{eq:moments}
 \begin{gathered}
 \av{f}=0,\qquad \norm{f}_2^2=\sigma^2,\qquad
 \av{p}=m,\qquad \norm{p}_2^2=1-C,\\
 \mathcal F_f(p)\coloneqq L\int_0^1Y\times p_*\,dt-\av{fp}=z .
 \end{gathered}
\end{equation}
The area depends only on the conditional mean velocity. The covariance
$\av{fp}$ also depends on how $c$ and $p$ vary together at each time.

To maximize $\Re W$ we try $C=a^2$. Then the variance vanishes and
the covariance drops out. Even in this case the direction of the area
vector matters.

\begin{proposition}\label{prop:circle}
Fix $L>0$ and suppose that $m=\Im U\ne0$ and $|U|<1$. Put
$n\coloneqq m/|m|$ and $R\coloneqq\sqrt{1-|U|^2}$.
In $\mathcal W_L(U)$ first maximize $\Re W$, then maximize $z\cdot n$
among those maximizers. The resulting values have $C=a^2$ and
\[
 z=\frac{LR^2}{2\pi}n+\frac{L|m|}{\pi}v,
 \qquad v\perp n,\quad |v|=R .
\]
In particular, $\mathcal W_L(U)$ is nonconvex.
\end{proposition}

\begin{proof}
The first maximum corresponds to $C=a^2$, provided this value is
attainable. It forces $f=0$ almost everywhere. Let $x$ be the
projection of $p_*$ onto $n^\perp$. Then $\int_0^1 x\,dt=0$, and
Lemma~\ref{lem:closed} gives
\[
 z\cdot n
 \le \frac{L}{2\pi}\int_0^1 |x|^2\,dt
 \le \frac{L}{2\pi}\av{|p-m|^2}
 =\frac{LR^2}{2\pi}.
\]
The second inequality is equality precisely when $p-m=x(t)$ almost
everywhere, since $x$ is the orthogonal projection of $p-m$ onto the
space of functions of time with values in $n^\perp$.
Write $R_\alpha$ for rotation about $n$ through the angle $\alpha$,
oriented by $v\mapsto n\times v$ in $n^\perp$. Equality in both
inequalities now requires
\[
 p(t)=m+x(t),\qquad x(t)=R_{2\pi t}v,\qquad
 v\perp n,\quad |v|=R .
\]
Conversely, every such $p$ makes $a+p(t)$ a unit quaternion. This
attains both maxima by Theorem~\ref{thm:representation}. The area
in $n^\perp$ is independent of the initial direction $v$, but the
mixed terms with the drift $m$ retain it. Their sum is
\[
 m\times\int_0^1(2t-1)x(t)\,dt
 =-\frac1\pi m\times(n\times v)=\frac{|m|}{\pi}v .
\]
This proves the formula for $z$. The midpoint of two opposite points
on the circle would still attain both maxima, but its transverse
component is zero. Hence it cannot belong to the fiber.
\end{proof}

\subsection{A criterion for membership}

Every linear inequality valid on the fiber holds at the missing
midpoint as well. We therefore prescribe the whole vector $z$.
For a fixed real fluctuation $f$ of mean zero and variance $\sigma^2$,
consider the least energy
\[
 \min\{\norm{p}_2^2:\av{p}=m,\ \mathcal F_f(p)=z\}.
\]
Any realizing function supplies such an $f$ and a velocity of energy
$1-C$. The converse presents two difficulties. Even a minimizer
of energy $1-C$ need not satisfy $(a+f)^2+|p|^2=1$ pointwise, and
the minimum may be smaller than $1-C$. We will show that the minimum
depends on $f$ only through its variance. We can then choose a new
$f$ to make the length constant and use a symmetric pair of directions
to supply any remaining energy.

For $z\ne0$ we will show that a minimizing velocity is affine in
$f$ along an axis $n$. In the perpendicular plane it rotates
at constant speed. Writing $w$ for the transverse velocity at time
$1/2$, we will obtain
\[
 p=(B-\kappa f)n+R_{(2t-1)\phi}w,\qquad \phi=L\kappa .
\]
Here $2\phi$ is the total turning angle. The relation $\phi=L\kappa$
will make the mixed area involving $f$ cancel the transverse covariance.
The comparison arc in Lemma~\ref{lem:arc} turns through less than
$2\pi$. Here the endpoint and the entire vector $z$ are prescribed.
More than one turn may be necessary, as we will see below.
A second variation in Section~\ref{sec:energy} gives $2\phi\le4\pi$.
The factors $D,T,A$ below give the mean, the mixed area with the
axial drift and the area of the rotation itself, respectively.

For $z\ne0$, take $\phi\in(0,2\pi]$ and put
\begin{equation}\label{eq:anglefunctions}
 \kappa\coloneqq\frac{\phi}{L},\qquad
 D\coloneqq\frac{\sin\phi}{\phi},\qquad
 T\coloneqq\frac{\sin\phi-\phi\cos\phi}{\phi^2},\qquad
 A\coloneqq\frac{\phi-\sin\phi\cos\phi}{2\phi^2}.
\end{equation}
Unlike the axis in Proposition~\ref{prop:circle}, the unit vector $n$
is free. Let $B$ denote the mean axial velocity. Averaging the velocity
above gives $Bn+Dw$. Its rotation contributes $LA|w|^2$ to the axial
component of $z$, while the axial covariance contributes
$-\av{f(B-\kappa f)}=\kappa\sigma^2$. The equations to be solved are
\begin{equation}\label{eq:parameters}
 m=Bn+Dw,\qquad
 z=(LA|w|^2+\kappa\sigma^2)n-LBTw .
\end{equation}
For example, on the circle of Proposition~\ref{prop:circle},
\[
 \phi=\pi,\quad B=|m|,\quad w=-v,\qquad D=0,\quad T=1/\pi .
\]
The mean cannot detect $w$, but the term $-LBTw$ still determines it.

To see why $\phi$ can exceed $\pi$, take $\sigma=0$ and suppose
$m,z$ are nonzero and parallel. Then $w\ne0$, and \eqref{eq:parameters}
gives $B^2T+DA|w|^2=0$. This is impossible for $0<\phi<\pi$ since
$D,T,A>0$. At $\phi=\pi$ it forces $B=0$, hence $m=0$.
Such pairs do occur. Take $0<b<1$, orthogonal imaginary units $I,J$,
and rotate about $I$, using the unit direction
\[
 V(t)=bI+\sqrt{1-b^2}\,\varepsilon(t) R_{4\pi t}J ,
 \qquad
 \varepsilon(t)=
 \begin{cases}1,&t<1/2,\\-1,&t\ge1/2.\end{cases}
\]
Each half contributes a full turn. Their mixed areas with the drift
cancel and their axial areas add, giving $U=bI$ and
$z=L(1-b^2)I/(4\pi)$ by \eqref{eq:moments}.

\begin{theorem}[Joint coefficient body]\label{thm:membership}
For $L>0$ and $\beta=e^{-L}$ let $U,W\in\HH$ be the proposed
normalized coefficients \eqref{eq:normalize}. Compute $a,m,C,z$ by
\eqref{eq:coordinates}. If $C\notin[a^2,1-|m|^2]$, the pair is
unattainable. Otherwise put $\sigma=\sqrt{C-a^2}$.

For $z\ne0$ take $\phi\in(0,2\pi]$, $B\in\R$ and $n,w\in\R^3$
with $|n|=1$ and $w\perp n$. Set $\kappa=\phi/L$. Then there exists a minimum energy
\begin{equation}\label{eq:cost}
 P\coloneqq\min\bigl\{B^2+|w|^2+\kappa^2\sigma^2:
  (\phi,n,B,w)\ \text{satisfies \eqref{eq:parameters}}\bigr\}.
\end{equation}
For $z=0$ set $P=|m|^2$, taking $\phi=\kappa=0$,
$D=1$, $T=A=0$ and any unit $n$, with $B=m\cdot n$ and $w=m-Bn$.
In both cases
\begin{equation}\label{eq:membership}
 W\in\mathcal W_L(U)\quad\Longleftrightarrow\quad C+P\le1 .
\end{equation}
Whenever $C+P\le1$, any minimizing choice of parameters gives a
zero-free slice regular self-map of $\B$ with
$(a_0,a_1,a_2)=(\beta,-2\beta LU,2\beta LW)$.
\end{theorem}

Section~\ref{sec:energy} proves the theorem and gives the construction.
A single solution of \eqref{eq:parameters} with cost at most $1-C$
already certifies membership. A solution with $\phi\le\pi$ gives
the minimum itself, as we prove in Section~\ref{sec:energy}.
For the general comparison of costs, Proposition~\ref{prop:finite}
in Section~\ref{sec:finite} gives a finite procedure that includes
the angles where $D=0$.

\section{Minimum energy and coefficient realization}\label{sec:energy}

For necessity we must work with the real part of the direction
in the representation of the given function. For sufficiency we
want to choose that real part to enforce unit length. We first
show why these two choices lead to the same minimum.

\subsection{Minimization with fixed real part}

Take any probability space carrying a time variable uniformly
distributed on $[0,1]$. In particular, one may take $[0,1]$ itself
with Lebesgue measure. We use $\av{\cdot}$ for integration on the
space and $p_*(t)=\E_t p$ for conditioning on time. As before,
$Y(t)=\int_0^t p_*(s)\,ds$. The formula for
$\mathcal F_f$ in \eqref{eq:moments} makes sense for every real
$f\in L^2$ and every $p\in L^2$ with values in $\R^3$.

\begin{proposition}\label{prop:minimum}
For any $L>0$, $m,z\in\R^3$ and $\sigma\ge0$ the minimum $P$
in \eqref{eq:cost} exists, with $P=|m|^2$ for $z=0$.
On any probability space with a uniform time variable on $[0,1]$,
let $f\in L^2$ be real with $\av{f}=0$ and $\norm{f}_2^2=\sigma^2$.
Then, with $\mathcal F_f$ as in \eqref{eq:moments},
\[
 \min\bigl\{\norm{p}_2^2:\ \av{p}=m,\ \mathcal F_f(p)=z\bigr\}=P .
\]
For $z\ne0$ the minimizers are precisely
\begin{equation}\label{eq:velocity}
 p=(B-\kappa f)n+x(t),\qquad x(t)=R_{2\phi t}v,\qquad
 v=R_{-\phi}w ,
\end{equation}
as $(\phi,n,B,w)$ runs through the minimizing tuples in \eqref{eq:cost},
with $\kappa=\phi/L$ and rotations about $n$. The same tuples work for
every such $f$. For $z=0$ the sole minimizer is $p=m$.
\end{proposition}

\begin{proof}
When $z=0$, the constant $p=m$ is admissible and uniquely minimizes
the energy by the mean constraint. Suppose henceforth that $z\ne0$.

\emph{Existence.}
For a velocity $q$ depending only on time, write
\[
 \mathbf A(q)\coloneqq\int_0^1
 \left(\int_0^t q(s)\,ds\right)\times q(t)\,dt .
\]
As $\mathcal F_f(p)=L\mathbf A(p_*)-\av{fp}$, we have exactly
\begin{equation}\label{eq:variation}
 \mathcal F_f(p+s h)=\mathcal F_f(p)+sD\mathcal F_f(p)h
                     +Ls^2\mathbf A(h_*) .
\end{equation}
We want a variation of mean zero that cancels the linear term
and supplies area in a prescribed unit direction $N$.
Identify the oriented plane $N^\perp$ with $\mathbb C$. The velocities
\[
 h(t)=\gamma_1e^{2\pi i t}+\gamma_2e^{4\pi i t},
 \qquad \gamma_1,\gamma_2\in\mathbb C ,
\]
have mean zero and form a real space of dimension four.
Since $D\mathcal F_f(p)$ takes values in $\R^3$, some nonzero $h$
in this space lies in its kernel. By Lemma~\ref{lem:closed},
\begin{equation}\label{eq:twofrequencies}
 \mathbf A(h)=\alpha N,\qquad
 \alpha=\frac{|\gamma_1|^2}{2\pi}+\frac{|\gamma_2|^2}{4\pi}
        \ge \frac{\norm{h}_2^2}{4\pi}>0 .
\end{equation}
Apply this with $p=m$ and $N=z/|z|$. Since $\mathcal F_f(m)=0$,
taking $s=\sqrt{|z|/(L\alpha)}$ gives $\mathcal F_f(m+s h)=z$.
We will use the lower bound on $\alpha$ at a minimizer.

A minimizing sequence has a weakly convergent subsequence in $L^2$.
The conditional means converge weakly in $L^2(0,1)$, since
conditional expectation is a bounded linear map. Their primitives
converge pointwise and are uniformly $1/2$-H\"older continuous by
the energy bound, hence converge uniformly. Pairing the primitives
with the conditional means gives convergence of the area vectors.
The mean and the covariance with fixed $f$ are weakly continuous.
Weak lower semicontinuity of the norm therefore gives a minimizer $p$.

\emph{First and second variations.}
On variations $h$ with $\av{h}=0$, integration by parts gives, for
$\lambda\in\R^3$,
\begin{equation}\label{eq:differential}
 \lambda\cdot D\mathcal F_f(p)h
 =\av{\bigl[L\lambda\times(2Y-m)-f\lambda\bigr]\cdot h}.
\end{equation}
Indeed, the primitive of $h_*$ vanishes at both ends, and the term
$-L\lambda\times m$ pairs to zero with $h$. If the derivative were
not onto $\R^3$, some $\lambda\ne0$ would make the vector in brackets
constant almost everywhere. Its scalar product with $\lambda$ would
force $f$ to be constant, hence zero. Differentiating
$\lambda\times Y$ in time would then give $p_*$ parallel to
$\lambda$, so $\mathcal F_f(p)=0$, contrary to $z\ne0$.
Thus the derivative is onto.

Minimizing $\norm{p}_2^2/2$ under the two constraints now gives
multipliers $\mu,\lambda\in\R^3$ such that
\begin{equation}\label{eq:multiplier}
 p=\mu+L\lambda\times(2Y-m)-f\lambda .
\end{equation}
Here $\lambda\ne0$, since a constant velocity gives $z=0$.
Put
\[
 \kappa\coloneqq|\lambda|,\qquad n\coloneqq\lambda/\kappa,\qquad
 \phi\coloneqq L\kappa .
\]
For every $h$ of mean zero in the kernel
of $D\mathcal F_f(p)$, the second variation gives
\begin{equation}\label{eq:secondvariation}
 \norm{h}_2^2-2\phi\, n\cdot\mathbf A(h_*)\ge0 .
\end{equation}
For the multiplier and the second variation, choose three mean-zero variations whose
images under the derivative form a basis. By the implicit function
theorem, $p+s h$ can be corrected in their span by a smooth term
of order $s^2$ to preserve $\mathcal F_f=z$. The first derivative
of the energy vanishes on this kernel, giving
\eqref{eq:multiplier}. Taking the second derivative of
$\norm{p}_2^2/2-\lambda\cdot\mathcal F_f(p)$ along the corrected
curve yields \eqref{eq:secondvariation}.

Apply the two-frequency construction again, now at the minimizer
$p$ with $N=n$. For the resulting nonzero $h$ in the kernel,
\eqref{eq:twofrequencies} and \eqref{eq:secondvariation} give
\[
 0\le\norm{h}_2^2-2\phi\alpha
 \le \left(1-\frac{\phi}{2\pi}\right)\norm{h}_2^2 .
\]
Thus $\phi\le2\pi$.

\emph{The rotating component.}
Taking the component along $n$ in \eqref{eq:multiplier} gives
$p\cdot n=B-\kappa f$, where $B\coloneqq m\cdot n$. The term
$-f\lambda$ is axial, so the perpendicular component $x$ depends
only on time and is absolutely continuous. Differentiating the remaining terms gives
\[
 x'=2\phi\,n\times x,\qquad
 x(t)-v=2\phi\,n\times X(t),\qquad
 X(t)\coloneqq\int_0^t x(u)\,du ,
\]
where $v\coloneqq x(0)$. The first identity gives \eqref{eq:velocity}
with $w=R_\phi v$ and the second will cancel the covariance.
Integrating about the midpoint of the rotation gives
\begin{equation}\label{eq:rotationintegrals}
 \int_0^1 x\,dt=Dw,\qquad
 \int_0^1 (2t-1)x\,dt=T n\times w,\qquad
 \int_0^1 X\times x\,dt=A|w|^2 n .
\end{equation}
The first two identities follow by integrating
\[
 x(t)=\cos((2t-1)\phi)w+\sin((2t-1)\phi)n\times w .
\]
For the third, $n\cdot(X\times x)=|w|^2(1-\cos(2\phi t))/(2\phi)$.

Set $b\coloneqq B-\kappa f$. The axial component is
\[
 n\cdot\mathcal F_f(p)=LA|w|^2-\av{fb}=LA|w|^2+\kappa\sigma^2 .
\]
For the perpendicular component write
$Y(t)=(\int_0^t b_*(s)\,ds)n+X(t)$. Since $X$ depends only on time,
$\int_0^1 b_*(t)X(t)\,dt=\av{bX}$. Integration by parts gives
\[
 \begin{aligned}
 \mathcal F_f(p)_{\perp}
 &=L n\times\bigl(BX(1)-2\av{bX}\bigr)-\av{fx}\\
 &=LB n\times\int_0^1(2t-1)x(t)\,dt
   +2L\kappa\,n\times\av{fX}-\av{fx}.
 \end{aligned}
\]
The two terms containing $f$ cancel. Indeed, since $\av{f}=0$,
\[
 \av{fx}=\av{f(x-v)}=2\phi\,n\times\av{fX}
                       =2L\kappa\,n\times\av{fX}.
\]
By the middle identity in \eqref{eq:rotationintegrals}, the remaining
term is $LBT\,n\times(n\times w)=-LBTw$.

This proves both equations in \eqref{eq:parameters}, and orthogonality
gives $\norm{p}_2^2=B^2+|w|^2+\kappa^2\sigma^2$. Conversely, for
every solution of \eqref{eq:parameters}, the same computation applied
to \eqref{eq:velocity} gives the prescribed $m,z$ and this energy
for every $f$ with the stated mean and variance. Since a minimizer
exists and yields such a solution, the two minima coincide and the
description of all minimizers follows.
\end{proof}

\smallskip
\noindent\emph{A sufficient condition for minimality.}
If a solution of \eqref{eq:parameters} has $0<\phi\le\pi$, then its
velocity \eqref{eq:velocity} minimizes the energy for every $f$ in
Proposition~\ref{prop:minimum}. For $\phi<\pi$ this velocity is unique
for each fixed $f$.

Indeed, set $\lambda=\kappa n$ and $\mu=Bn+v+L\lambda\times m$.
The identity $x-v=2\phi\,n\times X$ gives \eqref{eq:multiplier}
even before we know that $p$ is minimizing. If $p+h$ has the same
mean and satisfies the same vector constraint for this $f$, then
\eqref{eq:differential} and \eqref{eq:variation} give
\[
 \av{p\cdot h}=\lambda\cdot D\mathcal F_f(p)h
             =-\phi\,n\cdot\mathbf A(h_*).
\]
The projection of $h_*$ onto $n^\perp$ has mean zero and energy
at most $\norm{h}_2^2$. Hence Lemma~\ref{lem:closed} gives
\begin{equation}\label{eq:sufficient}
 \frac{\norm{p+h}_2^2-\norm{p}_2^2}{2}
 =\frac{\norm{h}_2^2}{2}-\phi\,n\cdot\mathbf A(h_*)
 \ge \frac12\left(1-\frac{\phi}{\pi}\right)\norm{h}_2^2 .
\end{equation}
This proves both assertions. At $\phi=\pi$ distinct minimizing
velocities can occur, as in the circle at $U=0$ in
Section~\ref{sec:boundary}.

\subsection{Restoring the unit length}

\begin{proof}[Proof of Theorem~\ref{thm:membership}]
For any function realizing $U,W$, take the representation from
Theorem~\ref{thm:representation} and keep its own $f=c-a$.
Proposition~\ref{prop:minimum} and \eqref{eq:moments} give
$P\le\norm{p}_2^2=1-C$. This proves necessity.

Conversely, assume \eqref{eq:precheck} and let $E\coloneqq C+P\le1$.
Fix minimizing parameters. By Proposition~\ref{prop:minimum} the \emph{same} parameters
give the required $m,z$ and energy $P$ for every new $f$ on $[0,1]$
of mean zero and variance $\sigma^2$.
For $c=a+f$ and $p$ given by \eqref{eq:velocity} the average squared
length is $E$. To make the length constant, require
\begin{equation}\label{eq:roots}
 c^2+|p|^2-E=(1+\kappa^2)(f^2-\sigma^2)+2(a-\kappa B)f=0 .
\end{equation}
If $\sigma=0$, take $f=0$. Otherwise the roots $f_-<0<f_+$ have
product $-\sigma^2$. Choose their proportions to give mean zero,
for instance by taking
\[
 f(t)=
 \begin{cases}
 f_-,&0\le t<f_+/(f_+-f_-),\\
 f_+,&f_+/(f_+-f_-)\le t\le1 .
 \end{cases}
\]
Averaging \eqref{eq:roots} now gives $\av{f^2}=\sigma^2$ as well.

If $E=1$, the desired unit direction is $c+p$. For $E<1$ we
can supply the missing energy in a direction orthogonal to $p(t)$.
Choose $e(t)$ measurably by normalizing the first nonzero projection
of a coordinate vector onto $p(t)^\perp$.

\begin{samepage}
At time $t$ take the two unit directions $c(t)+\tilde p$ with equal probabilities, where
\begin{equation}\label{eq:pad}
 \tilde p=p(t)\pm\sqrt{1-E}\,e(t),\qquad e(t)\perp p(t),\quad |e(t)|=1 .
\end{equation}
Since $f$ depends only on time, the new imaginary part satisfies
\[
 \E_t\tilde p=p(t),\qquad \av{f\tilde p}=\av{fp},\qquad
 \av{|\tilde p|^2}=P+1-E=1-C .
\]
Thus both terms in $\mathcal F_f$ are preserved.
\end{samepage}
Theorem~\ref{thm:representation} gives the required function, also
for $z=0$ with $\kappa=0$ and $p=m$.
\end{proof}

\subsection{A pair with nonzero covariance}\label{sub:example}
The circle in Section~\ref{sec:joint} has $\sigma=0$.
To see how the two roots work when the covariance matters, take
$L=\pi/2$, orthogonal imaginary units $I,J$, and prescribe
\[
 a=0,\quad C=\sigma^2,\quad m=\tfrac12 I+\tfrac1\pi J,\quad
 z=(\tfrac18+\sigma^2)I-\tfrac1{2\pi}J .
\]
We compare $\sigma=1/4$ and $\sigma=1/2$. For both, the choice
\[
 n=I,\qquad \phi=\pi/2,\qquad B=1/2,\qquad w=J/2
\]
solves \eqref{eq:parameters}, since $D=2/\pi$, $T=4/\pi^2$ and
$A=1/\pi$.

Here $\phi=\pi/2$, so \eqref{eq:sufficient} bounds the increase
in half the energy below by $\norm{h}_2^2/4$ for any feasible
variation $h$ at fixed $f$. We obtain
\[
 P=\tfrac12+\sigma^2,\qquad E=\tfrac12+2\sigma^2,\qquad
 2(f^2-\sigma^2)-f=0,
\]
where the last equation is \eqref{eq:roots}. For $\sigma=1/4$,
$E=5/8$ and $|\tilde p-p|=\sqrt{3/8}$ in \eqref{eq:pad}. For $\sigma=1/2$,
$E=1$, so every representation minimizes the energy for its own $f$.
The real part of the direction must then take the values $(1\pm\sqrt5)/4$.
We return to their order in Section~\ref{sec:boundary}.

\subsection{The two distances behind the minimum}\label{sub:distances}
The variance determines which distance gives $P$. In the two
geometric models the minimizing property up to $\phi=\pi$ is
also reflected in the distance results of Li and Zhang~\cite{LiZhang}
and Bao~\cite{Bao}, respectively. Estimate \eqref{eq:sufficient}
applies directly to the real fluctuation of a given function.

For $\sigma=0$, taking the conditional mean of $p$ preserves the
constraints and can only lower the energy. The path $Y$ has a horizontal
lift with central velocity $Y\times Y'/2$ in the free step-two group
with law
\[
 (x,t)(y,u)=(x+y,t+u+x\times y/2),\qquad x,t,y,u\in\R^3.
\]
Conversely every horizontal curve from the origin is such a lift.
With $d_{\rm CC}$ denoting Carnot--Carath\'eodory distance from the
origin, we obtain
\[
 P=d_{\rm CC}\bigl(m,z/(2L)\bigr)^2 .
\]
Indeed, on a unit time interval the minimum energy is the squared
distance by Cauchy--Schwarz and constant-speed parametrization.
The rotating velocities are familiar from the geometry of this
distance~\cite{MM}. For instance, put $b\coloneqq |m|>0$
and take $n=m/b$, $R=\sqrt{1-|U|^2}$ as in Proposition~\ref{prop:circle}.
Write $z_\perp=z-(z\cdot n)n$. In the coordinates of Li, Mao and
Zhang~\cite{LiMaoZhang} the circle in that proposition corresponds to
\[
 (u_1,u_2)
 =\frac{2}{Lb^2}(z\cdot n,|z_\perp|)
 =\left(\frac{R^2}{\pi b^2},\frac{2R}{\pi b}\right),\qquad
 u_2=2\sqrt{u_1/\pi}.
\]
With $\alpha=R/b$, Li's distance formula~\cite{Li} gives
$P=b^2(1+\alpha^2)=1-a^2$ on this circle. Off the parabola for
$u_1,u_2>0$, the stationary expression for $P/b^2$ has the form
$H(\theta)+u\cdot\theta$~\cite[Theorems 2.1 and 2.2]{LiMaoZhang}.
Thus $\partial_{u_2}(P/b^2)=\theta_2$ at the stationary point,
negative below the parabola and positive above it. By continuity
the center $u_2=0$ costs strictly more.
Li and Zhang~\cite{LiZhang} describe the minimizing geodesic
for each point of the circle.
Proposition~\ref{prop:circle} identifies the directions that realize
these values in the function class.

For any $\sigma\ge0$, Proposition~\ref{prop:minimum} allows a new
choice of probability space. Take $f=\sigma\varepsilon$ on the product
of $[0,1]$ and a sign space, with $\varepsilon=\pm1$ equally likely and
independent of time. Write $p=q(t)+\varepsilon r(t)$. Then
\begin{equation}\label{eq:split}
 \begin{aligned}
  Y'&=q,\qquad \int_0^1q\,dt=m,\qquad
  z=L\int_0^1Y\times q\,dt-\sigma\int_0^1 r\,dt,\\
  \norm{p}_2^2&=\norm{q}_2^2+\norm{r}_2^2 .
 \end{aligned}
\end{equation}
For fixed $q$, replacing $r$ by its average preserves $z$ and
can only lower the energy. Thus a minimizing $r$ is constant,
and $r=0$ if $\sigma=0$. This description will let us scale the
area and covariance together in Section~\ref{sec:boundary}.

For $\sigma>0$ use the sign convention of Bao~\cite{Bao}, with the opposite
cross product in the group law and the Euclidean metric at the
identity extended by left translations. Set
\[
 s\coloneqq 2L/\sigma,\qquad \xi\coloneqq sY,\qquad
 \eta(0)=0,\qquad \eta'=\xi'\times\xi/2+s r.
\]
The left-translated velocity is $(s q,s r)$. We chose $s$ so that
$s^2\sigma/(2L)=s$. Thus \eqref{eq:split} gives
\[
 \eta(1)=-\frac{s^2}2\int_0^1 Y\times q\,dt+s\int_0^1r\,dt
        =-\frac{s^2}{2L}z,\qquad \xi(1)=sm .
\]
This correspondence is reversible, since each
curve starting at the origin determines $q$ and $r$ by these same
identities. Hence for the Riemannian distance from the origin we have
\[
 P=s^{-2}d_{\rm R}\bigl(sm,-s^2z/(2L)\bigr)^2 .
\]
For the minimizer in Section~\ref{sub:example},
$c^2+|p|^2=E+2(f^2-\sigma^2)-f$.
Taking $f=\sigma\varepsilon$ preserves $P$ but gives two squared
lengths $E\pm\sigma$. At $\sigma=1/2$ these are $1/2$ and $3/2$,
even though $E=1$. The two roots of \eqref{eq:roots} give
constant squared length $E$.

\subsection{The fibers at real first coefficients}
When $m=0$, the equation $m=Bn+Dw$ leaves only axial motion or
complete turns in the transverse plane. This determines all the
intermediate radii as well as the largest one.

\begin{proposition}\label{prop:real}
For $t>0$ define the convex set
\[
 \mathcal D_t\coloneqq\operatorname{conv}\bigl(
 \overline{\B}\cup\{1+y:y\in\Im\HH,\ |y|\le t\}\bigr).
\]
For every real $a$ with $|a|\le1$,
\[
 \mathcal W_L(a)=(L-1)a^2+(1-a^2)\mathcal D_{L/\pi}.
\]
\end{proposition}

\begin{proof}
For $|a|=1$ the formula follows from the equality case of $|U|\le1$.
For $|a|<1$, fix $a^2\le C\le1$ and write
$R\coloneqq\sqrt{1-C}$. At $z=0$ we have $P=0$.
Let $\rho\coloneqq |z|>0$ and $t\coloneqq L/\pi$. We can solve
\eqref{eq:parameters} with $B=0$, $n=z/\rho$ and $\phi\le\pi$.
For $\rho\le\sigma^2/t$, take $w=0$, $\kappa=\rho/\sigma^2$.
Here $\sigma>0$ and $\phi=L\kappa\le\pi$.
For $\rho>\sigma^2/t$, take $\phi=\pi$ and
$|w|^2=2(\rho-\sigma^2/t)/t$ with $w\perp n$.
Then $D=0$, $A=1/(2\pi)$, so $Dw=0$ and
$LA|w|^2+\kappa\sigma^2=\rho$. In both cases
\eqref{eq:sufficient} gives the minimum,
\[
 P=\begin{cases}
 \rho^2/\sigma^2,&0<\rho\le\sigma^2/t,\\
 2\rho/t-\sigma^2/t^2,&\rho>\sigma^2/t .
 \end{cases}
\]
For $\sigma>0$ this also follows from the vertical
distance formula of Bao~\cite[(5.11)]{Bao} with the scaling in
Section~\ref{sub:distances}.

Inverting $P\le R^2$ gives the entire ball
\[
 |z|\le
 \begin{cases}
 \sigma R,& R\le \sigma/t,\\
 (tR^2+\sigma^2/t)/2,& R>\sigma/t .
 \end{cases}
\]

Finally normalize the real coordinate by
\[
 r\coloneqq\frac{\Re W-(L-1)a^2}{1-a^2}
 =1-\frac{2\sigma^2}{1-a^2}.
\]
As $C$ varies, $r$ runs from $1$ to $-1$. Since $2z=\Im W$, at
each $r$ the radius of the normalized imaginary part is
\[
 \max\frac{|\Im W|}{1-a^2}
 =
 \begin{cases}
 \sqrt{1-r^2}, & -1\le r\le (1-t^2)/(1+t^2),\\[2pt]
 \tfrac12\bigl(t(1+r)+(1-r)/t\bigr),
    &(1-t^2)/(1+t^2)\le r\le1 .
 \end{cases}
\]
The second graph is the segment from the point of tangency on the
upper unit semicircle to $(1,t)$. These sections are exactly those
of $\mathcal D_t$.
\end{proof}

At $a=0$ this recovers the body $\mathcal D_{L/\pi}$ of
Ren and Zhao~\cite{RZ}. Together with Proposition~\ref{prop:circle}
and the singleton fibers for $|U|=1$, this proves the convexity
classification in Theorem~\ref{thm:fibres}.

One turn and two turns can give the same pair at different costs.
For $U=0$ and $W=1+(L/(2\pi))I$ we have $C=0$. The choices
$\phi=\pi,2\pi$ give costs $1/2$ and $1$, respectively. One choice
uses all the available energy, yet $P=1/2$.

\section{Star-shaped fibers and boundary functions}\label{sec:boundary}

The missing center in Proposition~\ref{prop:circle} raises a question.
Is there a point of the fiber that can be joined to every other point
by a segment in the fiber? In the coordinates \eqref{eq:coordinates},
\[
 W=W_0-2\sigma^2+2z,\qquad W_0\coloneqq(L-1)U^2+1-|U|^2 .
\]
Thus a contraction towards $W_0$ requires us to scale the variance
and the vector $z$ by the same factor. The construction below also
identifies the two parts of the boundary.

\begin{proposition}\label{prop:interior}
Fix $L>0$ and $|U|\le1$. The fiber $\mathcal W_L(U)$ is star-shaped
about $W_0=(L-1)U^2+1-|U|^2$. For any attainable pair $(a_1,a_2)$
use \eqref{eq:normalize}, \eqref{eq:coordinates} and Theorem~\ref{thm:membership}
for $U,W,C,\sigma,P$. The following are equivalent.
\begin{enumerate}
\item[(i)] $(a_1,a_2)$ is interior to $\mathcal C_\beta$ in $\HH^2$.
\item[(ii)] $W$ is interior to $\mathcal W_L(U)$ in $\HH$.
\item[(iii)] $\sigma>0$ and $C+P<1$.
\end{enumerate}
\end{proposition}

\begin{proof}
Take $W\in\mathcal W_L(U)$ and a minimizing $q,r$ in
\eqref{eq:split}, with $r$ constant. We keep the endpoint $m$ fixed.
To multiply the area by $s^2$, $0<s<1$, follow the path scaled by $s$
in time $s$, then finish along the line through $0$ and $m$. Set
\[
 q_s(t)\coloneqq
 \begin{cases}
 q(t/s),&0\le t<s,\\
 m,&s\le t\le1,
 \end{cases}
 \qquad r_s\coloneqq s r,\qquad \sigma_s\coloneqq s\sigma .
\]
The first part ends at $sm$ and the straight part adds no vector area.
Thus $\int_0^1q_s=m$ and
\[
 L\mathbf A(q_s)-\sigma_s r_s
 =s^2\bigl(L\mathbf A(q)-\sigma r\bigr)=s^2z .
\]
These are the constraints for $W_s=W_0+s^2(W-W_0)$. Write
$C_s=a^2+s^2\sigma^2$ and let $P_s$ be the corresponding minimum.
The trial velocities give
\begin{equation}\label{eq:contraction}
 \begin{aligned}
 C_s+P_s
 &\le a^2+s^2(\sigma^2+|r|^2)+s\norm{q}_2^2+(1-s)|m|^2\\
 &\le s(C+P)+(1-s)|U|^2\le1 .
 \end{aligned}
\end{equation}
Since $P_s\ge |m|^2$, the preliminary bounds \eqref{eq:precheck}
hold as well. Theorem~\ref{thm:membership} now gives $W_s$ in the
fiber. At $s=0$ use $q_0=m$ and $r_0=0$. This proves star-shapedness.

Intersecting an open ball about the pair with the subspace of fixed
$a_1$ gives (i) $\Rightarrow$ (ii). If (ii) holds, then $|U|<1$
by Corollary~\ref{cor:first}, and $\sigma>0$ since otherwise increasing
$\Re W$ violates $C\ge a^2$. In particular $W\ne W_0$. Extend the
segment from $W_0$ through $W$ a little within the fiber. Applying
\eqref{eq:contraction} from this farther point to $W$ gives $C+P<1$.
Thus (ii) implies (iii).

Suppose (iii) holds. Since $\sigma>0$, the constant vector $r$ in
\eqref{eq:split} is $(L\mathbf A(q)-z)/\sigma$. Use
$(a,m,\sigma,z)$ as local coordinates by \eqref{eq:coordinates}.
For nearby values, denoted by tildes, take
\[
 \tilde q=q+\tilde m-m,\qquad
 \tilde r=\frac{L\mathbf A(\tilde q)-\tilde z}{\tilde\sigma}.
\]
This choice is continuous and recovers $q,r$ at the original pair,
since the minimizing $r$ is constant.
Thus $\tilde C+\norm{\tilde q}_2^2+|\tilde r|^2<1$ still holds.
It implies both $\tilde C<1-|\tilde m|^2$ and $\tilde C+\tilde P<1$.
Theorem~\ref{thm:membership} gives (i).
\end{proof}

In particular, when $\sigma>0$ the open segment from $W_0$ to $W$
is interior to the fiber by \eqref{eq:contraction}. At $\sigma=0$
the whole segment lies on the face of maximal real part.
We first treat all pairs with $C+P=1$, including those on this face.

\subsection{Equality in the energy constraint}

In the second case of Section~\ref{sub:example}, the two real
values have fixed proportions but can be arranged in any order.
Order generally affects even the second coefficient, as the
example with $J,K$ in Section~\ref{sec:representation} shows.
Here the rotation in \eqref{eq:velocity} makes the generators
commute in a moving frame. This will determine the entire function
from each minimizing tuple.

\begin{theorem}\label{thm:full}
Fix a pair $(a_1,a_2)$ attained in $\mathcal Z_\beta$,
$\beta=e^{-L}$, $L>0$. Use $a,m,C,z,\sigma$ from \eqref{eq:coordinates}.
Suppose the minimum energy $P$ in Theorem~\ref{thm:membership} equals $1-C$.
For each minimizing tuple $(\phi,n,B,w)$ in \eqref{eq:cost}, put
\[
 \kappa\coloneqq\phi/L,\quad v\coloneqq R_{-\phi}w,\quad \tau\coloneqq\phi n,\quad
 J_0(\zeta)\coloneqq
 \av{\frac{1}{1-2(a+f)\zeta+\zeta^2}} .
\]
Here $R_{-\phi}$ rotates about $n$ and the brackets denote expectation.
The variable $f$ has the mean-zero distribution on the two roots of
\eqref{eq:roots} if $\sigma>0$, and $f=0$ if $\sigma=0$.
For $z=0$ take $\phi=\kappa=0$, $n$ any unit vector,
$B=m\cdot n$ and $w=m-Bn$.

In the commuting variable of Theorem~\ref{thm:representation},
all zero-free slice regular self-maps of $\B$ with coefficients
$\beta,a_1,a_2$ are given by
\begin{equation}\label{eq:boundaryfunction}
 \begin{aligned}
 S(\zeta)&=-L(1-\zeta^2)J_0(\zeta),\\
 d(\zeta)&=J_0(\zeta)\big[(1+\zeta^2)\tau
              -2L\zeta\{v+(B+\kappa a)n\}\big],\\
 h(\zeta)&=\exp\big(S(\zeta)+d(\zeta)\big)\exp(-\tau).
 \end{aligned}
\end{equation}
For $z=0$ there is just one function. For $z\ne0$ distinct minimizing
tuples give distinct functions.
\end{theorem}

\begin{proof}
Represent any such $h$ by Theorem~\ref{thm:representation}, and retain
its own $f=c-a$. On this probability space $\norm{p}_2^2=1-C=P$.
Proposition~\ref{prop:minimum} therefore gives
\[
 p=(B-\kappa f)n+R_{2\phi t}v
\]
for a minimizing tuple, including $p=m$ if $z=0$.
Subtracting $C+P=1$ from $(a+f)^2+|p|^2=1$ gives \eqref{eq:roots}.
This fixes the law of $f$ on the whole space, though its conditional
law may depend on time.

Write $\Delta_c(\zeta)\coloneqq1-2c\zeta+\zeta^2$.
For $c^2+|p|^2=1$ we have
\[
 G_{c+p}(\zeta)=\frac{1-\zeta^2+2\zeta p}{\Delta_c(\zeta)} .
\]
Set $K(t)\coloneqq H(t)\exp(t\tau)$ in \eqref{eq:ode}.
Conjugation by $\exp(-t\tau)$ sends $p$ to $(B-\kappa f)n+v$.
The same relation $\phi=L\kappa$ that canceled the transverse
covariance now removes $f$ from the numerator. On putting the
rotation term $\tau$ over the denominator $\Delta_c$, the two terms
in $f$ sum to
\[
 -2\zeta f\tau+2L\kappa\zeta fn=0,
\]
since $L\kappa=\phi$. Thus $\dot K$ equals $K$ times
\[
 \E_t\big(\Delta_{a+f}(\zeta)^{-1}\big)
 \big[-L(1-\zeta^2)+(1+\zeta^2)\tau-2L\zeta\{v+(B+\kappa a)n\}\big] .
\]
Only the central scalar factor varies with $t$, and its integral is
$J_0(\zeta)$. Integration and right multiplication by $\exp(-\tau)$
give \eqref{eq:boundaryfunction}. Conversely, the construction of
Section~\ref{sec:energy} realizes every minimizing tuple, so every
listed function occurs. If $z=0$, then $\tau=0$ and $v+Bn=m$,
independently of $n$. Lemma~\ref{lem:separation} below proves the remaining assertion.
\end{proof}

\begin{lemma}\label{lem:separation}
For fixed $\beta,a_1,a_2$ as in Theorem~\ref{thm:full} with $z\ne0$,
the function in \eqref{eq:boundaryfunction} determines $(\phi,n,B,w)$.
\end{lemma}

\begin{proof}
Suppose two tuples give the same function, and use subscripts $1,2$
for their respective quantities. For real $0<\zeta<1$, $S_i$ is real
and $d_i$ is purely imaginary. Hence $|h(\zeta)|=e^{S_i(\zeta)}$
determines $S_i$ and therefore $J_0$. Cancelling the real factor gives
\begin{equation}\label{eq:twoexp}
 e^{d_1}=e^{d_2}q,\qquad q\coloneqq e^{-\tau_2}e^{\tau_1}.
\end{equation}
The constant $q$ is a unit quaternion.
If $v_1=v_2=0$, then $z=\kappa_i\sigma^2 n_i\ne0$ determines
$\kappa_i,n_i$ and $B_i=m\cdot n_i$, as required.
Otherwise assume $v_1\ne0$. We will use two real points at which
$e^{d_1}$ is a scalar. To find them set
\[
 y\coloneqq\frac{1+\zeta^2}{2\zeta},\qquad
 g(y)\coloneqq 2\zeta J_0(\zeta)
       =\av{\frac{1}{y-a-f}} .
\]
The two rational functions $g$ agree for $y>1$, hence are identical.
Their largest pole $c_+\le1$ is the largest value of $a+f$ of
positive mass. Thus $g>0$ on $(c_+,\infty)$ and $g(y)\to+\infty$
as $y\downarrow c_+$. In this variable
\begin{equation}\label{eq:affinevector}
 d_i=g(y)\bigl[y\tau_i-L\{v_i+(B_i+\kappa_i a)n_i\}\bigr].
\end{equation}
Both sides of \eqref{eq:twoexp}, written in $y$, are real analytic
on $(c_+,\infty)$, so the identity holds throughout this interval.

Since $v_1\perp\tau_1$, we have $|d_1|\ge L|v_1|g(y)\to\infty$
at the pole. Choose two distinct values of $y$ at which $|d_1|$
is an integer multiple of $\pi$. At both points
$e^{d_1}=\pm1$ and $e^{d_2}=\pm q^{-1}$ with matching signs.
If $q$ were nonreal, the formula $e^d=\cos|d|+d\,\sinc|d|$ would
make $d_2/g$ parallel to $\Im q$ at both points. Being affine in $y$,
it would lie on that line everywhere. By \eqref{eq:twoexp} so would
the vector part of $e^{d_1}$. This is impossible on any open interval
where $\sin|d_1|\ne0$, since the two coefficients of $d_1/g$
in \eqref{eq:affinevector} are independent. Thus $q=\pm1$.

The vector parts in \eqref{eq:twoexp} now imply
$(d_1/g)\times(d_2/g)=0$ on such an interval, hence identically.
The quadratic and constant coefficients of this polynomial make
the two slopes proportional and the two constant terms proportional.
By independence, the linear coefficient equates the two ratios.
Thus $d_2=\alpha d_1$ for a real constant $\alpha$.
Then $e^{(1-\alpha)d_1}=\pm1$, forcing $\alpha=1$ since $|d_1|$
is continuous and unbounded. Comparing coefficients gives
$\tau_1=\tau_2$, hence the same $\phi,n$, and then the same
$B=m\cdot n$, $v$ and $w$.
\end{proof}

For instance, at $U=0$ and $W=1+(L/\pi)I$ we have $C=\sigma=0$.
In \eqref{eq:parameters}, $B=0$ and $Dw=0$, but $z\ne0$ requires
$w\ne0$. Thus $n=I$ and $\phi=\pi$ or $2\pi$, with respective
costs $|w|^2=1$ and $2$. All minimizers have $\phi=\pi$ and
$w=-J$ for an arbitrary imaginary unit $J\perp I$.
Substituting $v=J$ and $J_0=(1+\zeta^2)^{-1}$
in \eqref{eq:boundaryfunction} recovers the circle of functions
found by Ren and Zhao~\cite{RZ}.

\subsection{The flat part of the boundary}

When $\sigma=0$ the direction has constant real part $a$. This leaves a
single scalar variable in the ordered series. The coefficients $I_k(u)$
below are obtained from Chen's iterated integrals~\cite{KTChen}
by multiplying the tensor factors in $\HH$.
Chevyrev and Lyons~\cite{CL} separate full path signatures by varying
the matrix representation. Here the quaternionic integrals suffice to
distinguish the functions, even when the paths are not unique.

\begin{theorem}\label{thm:flat}
Fix a pair $(a_1,a_2)$ attained in $\mathcal Z_\beta$,
$\beta=e^{-L}$, $L>0$, with
$\sigma=0$ and $C+P<1$ in Theorem~\ref{thm:membership}.
Use $a,m,z$ from \eqref{eq:coordinates}.
Let $u$ run through the measurable velocities in $\R^3$ satisfying
\begin{equation}\label{eq:flatpaths}
 |u(t)|\le\sqrt{1-a^2}\ \text{a.e.},\qquad
 \int_0^1u=m,\qquad
 L\int_0^1\left(\int_0^t u(s)\,ds\right)\times u(t)\,dt=z.
\end{equation}
With $u$ viewed as purely imaginary and $\zeta$ commuting as in
Theorem~\ref{thm:representation}, define
\[
 I_k(u)\coloneqq
 \int_{0<t_1<\cdots<t_k<1}u(t_1)\cdots u(t_k)\,dt_1\cdots dt_k,\qquad
 \eta(\zeta)\coloneqq\frac{-2L\zeta}{1-2a\zeta+\zeta^2}.
\]
Then all zero-free slice regular self-maps of $\B$ with coefficients
$\beta,a_1,a_2$ are given by
\begin{equation}\label{eq:orderedseries}
 h(\zeta)=
 \exp\!\left(-L\frac{1-\zeta^2}{1-2a\zeta+\zeta^2}\right)
 \left(1+\sum_{k\ge1}\eta(\zeta)^k I_k(u)\right).
\end{equation}
Two velocities give the same function precisely when all their
quaternionic integrals $I_k$ agree. For each such coefficient pair the
set of distinct functions has the cardinality of the continuum.
\end{theorem}

\begin{proof}
In \eqref{eq:ode}, $c=a$ almost everywhere, so the denominator of
$G_{c+p}$ is independent of time and the conditional law enters only
through $u(t)=p_*(t)$. This velocity satisfies \eqref{eq:flatpaths}
by \eqref{eq:moments}. Conversely, for each such $u$, take $c=a$
and give equal weight to the two velocities
\[
 u(t)\pm\sqrt{1-a^2-|u(t)|^2}\,e(t),
\]
where $e(t)$ is a measurable unit vector perpendicular to $u(t)$,
as in \eqref{eq:pad}. This gives unit directions with the required
moments. Removing the scalar exponential from \eqref{eq:ode} and
iterating the equation gives \eqref{eq:orderedseries}, with
$|I_k(u)|\le(1-a^2)^{k/2}/k!$. Since $\eta(0)=0$ and
$\eta'(0)=-2L\ne0$, the series in $\eta$ can be recovered from $h$
near zero. This proves the criterion for equality.

At $U=0$ one can vary the third coefficient by combining circles
of opposite orientation, as in the construction of Ren and
Zhao~\cite{RZ}. For a general endpoint we first need room to insert
a loop without changing the area. Start with a minimizing velocity
on $[0,1]$. By \eqref{eq:velocity} with
$f=0$ it has constant speed $\sqrt P$, also when $z=0$.
Traverse the same path in time $1-\delta$, where
\[
 0<\delta<1-\sqrt{P/(1-a^2)} .
\]
The new speed $\sqrt P/(1-\delta)$ is below $\sqrt{1-a^2}$.
A change of variables in the ordered integrals leaves every $I_k$
unchanged. In the remaining time append a loop of zero displacement and
zero vector area. Traversing a square and immediately retracing
it would cancel the whole ordered product. We translate the return
square so that cancellation stops at order two. Choose orthogonal
imaginary units $i,j$. For $0<\rho\le\delta\sqrt{1-a^2}/10$
let $\Gamma$ be the square with successive displacements
$\rho i,\rho j,-\rho i,-\rho j$. Traverse $\Gamma$, move by $\rho i$,
traverse the translated square in reverse, and return by $-\rho i$.
The two squares have opposite vector areas, unchanged by translation,
and the straight segments retrace each other. The total length is
$10\rho$, so constant speed on this part respects \eqref{eq:flatpaths}.

For $[x,y]=xy-yx$, the ordered product along the square is
\[
 Q=e^{\eta\rho i}e^{\eta\rho j}e^{-\eta\rho i}e^{-\eta\rho j}
   =1+\eta^2\rho^2[i,j]+O(\eta^3).
\]
The appended loop multiplies the ordered series on the right by
\[
 Qe^{\eta\rho i}Q^{-1}e^{-\eta\rho i}
 =1+\eta^3\rho^3[[i,j],i]+O(\eta^4).
\]
Since $[[i,j],i]=4j$, the coefficient of $\zeta^3$ changes by
$-32\beta L^3\rho^3 j$. With the initial path and $\delta$ fixed,
we may vary $j$ over all imaginary units, choosing $i\perp j$,
and include $\rho=0$ by resting. Thus the values of $a_3$ contain
a three-dimensional ball in a translate of $\Im\HH$.
This gives a continuum of functions, and there can be no more since
each is determined by a sequence of quaternions.
\end{proof}

\subsection{Two circles in the same fiber}\label{sub:circles}
Fix $0<L<3$ and a first coefficient of an extremal in
Theorem~\ref{thm:sharp}. Write $x=x_L$, $r=\sinc x$ and $U=rK$
for an imaginary unit $K$. The values of $W$ attaining the largest
modulus form the circle
\[
 W=W_0+g_L(x)\sin x\,I,\qquad
 W_0=1-Lr^2,\quad I\perp K,\quad I^2=-1 .
\]
Indeed, take $J=e^{-xI}K$ in Theorem~\ref{thm:sharp}.
The real part follows from \eqref{eq:arcvalues}.
Each point of this circle determines a unique function. Its center
$W_0$ is a star center of the entire fiber by
Proposition~\ref{prop:interior}. There $C=\sigma=z=0$ and $P=r^2<1$,
so a continuum of functions realizes $W_0$ by Theorem~\ref{thm:flat}.

On the same part of the boundary with maximal real part,
Proposition~\ref{prop:circle} gives another circle. Its plane has
$z\cdot K=L(1-r^2)/(2\pi)>0$, whereas the first has $z\cdot K=0$.
The center of this second circle is unattainable.

\section{A finite test for membership}\label{sec:finite}

For prescribed $\beta,a_1,a_2$, compute $U,W$ by \eqref{eq:normalize}
and $a,m,C,z$ by \eqref{eq:coordinates}. If \eqref{eq:precheck} fails, the pair is
unattainable. Otherwise set $\sigma=\sqrt{C-a^2}$. For $z=0$ we already
know $P=|m|^2$. For $z\ne0$, we can recover the lengths and relative
position of $m,z$ from their Gram matrix. This allows us to eliminate
the directions in \eqref{eq:parameters} even at the zeros of $D$.

\begin{proposition}\label{prop:finite}
Fix $L>0$, $m,z\in\R^3$ and $\sigma\ge0$ with $z\ne0$.
As $(\phi,n,B,w)$ ranges over the solutions of \eqref{eq:parameters}
with $\phi\in(0,2\pi]$, $|n|=1$ and $w\perp n$, the triple
$(\phi,|w|^2,B)$ takes only finitely many values. They can be found
by solving polynomial and strictly monotone equations in one
variable, with exact real comparisons. The minimum of
$B^2+|w|^2+(\phi\sigma/L)^2$ over these triples is $P$.
Thus $C+P\le1$ decides membership in $\mathcal C_\beta$ after \eqref{eq:precheck}.
\end{proposition}

\begin{proof}
Put
\[
 M\coloneqq |m|^2,\qquad Q\coloneqq m\cdot z,\qquad Z\coloneqq |z|^2,
 \qquad r\coloneqq |w|^2,\qquad u\coloneqq M-D^2r .
\]
For $\phi\in(0,2\pi]$ use $D,T,A$ from \eqref{eq:anglefunctions} and
$\kappa=\phi/L$. Seek common real roots of
\begin{equation}\label{eq:gram}
 \begin{aligned}
 F(r)&=u\big[L(A-DT)r+\kappa\sigma^2\big]^2-Q^2,\\
 G(r)&=(LAr+\kappa\sigma^2)^2+L^2uT^2r-Z .
 \end{aligned}
\end{equation}
Require $r,u\ge0$ and retain each $B=\pm\sqrt u$ satisfying
\[
 B\big[L(A-DT)r+\kappa\sigma^2\big]=Q .
\]
Indeed, $u=B^2$ follows from the squared length of $m$. The last
equation restores the sign of the inner product lost on squaring,
and $G(r)=0$ fixes the squared length of $z$. Hence the two sides of
\eqref{eq:parameters} have the same Gram matrix. Start with any
orthogonal $n,w$ with $|n|=1$, $|w|^2=r$. A single rotation brings
the resulting pair to $m,z$, since the isometry between their spans
extends to a rotation in dimension three. This works also for
collinear vectors or a zero vector.

The degrees of $F,G$ in $r$ are at most
three and two. Let $\mathcal R(\phi)$ be the determinant in monomial
bases of the Sylvester map
\[
 (b,c)\longmapsto bF+cG,\qquad
 \deg b<2,\quad \deg c<3,\quad \deg(bF+cG)<5 .
\]
A common root forces $\mathcal R(\phi)=0$, since every polynomial
in the image must vanish there. The apparent singularities of
$D,T,A$ at zero are removable, so $\mathcal R$ is entire in $\phi$.

To prove that $\mathcal R$ is not identically zero, we use angles
where the mixed term vanishes but $D\ne0$. Take the roots of
$\tan\phi=\phi$ in $(\pi,3\pi/2)$ and $(2\pi,5\pi/2)$. The second
angle is used only to test the entire function. At both angles
\[
 T=0,\qquad D^2=\frac{1}{1+\phi^2},\qquad A=\frac{\phi D^2}{2}.
\]
Thus $F,G$ have degrees three and two and $F-uG=uZ-Q^2$.
Since $Z>0$, a common complex root would satisfy
\[
 D^2r=M-\frac{Q^2}{Z},\qquad
 \phi^2\left[\frac L2\left(M-\frac{Q^2}{Z}\right)
                   +\frac{\sigma^2}{L}\right]^2=Z .
\]
The second equation holds at most at one positive angle, even if
$M=0$. At the other angle $F,G$ are relatively prime. Then
$bF+cG=0$ implies that $G$ divides $b$, forcing $b=c=0$.
The determinant is therefore nonzero there.

It follows that $\mathcal R$ has only finitely many zeros in $[0,2\pi]$.
At each positive zero in this interval, $G$ is a nonzero polynomial.
For $\sigma=0$ its constant coefficient is $-Z<0$.
For $\sigma>0$, since $A>0$, its linear coefficient is
\[
 [r]G=2LA\kappa\sigma^2+L^2MT^2>0 .
\]
Solve $G(r)=0$ at each such angle, retain the real roots satisfying
$F(r)=0$, and check nonnegativity and the sign of $B$ as above.
This gives finitely many triples.

\smallskip
\noindent\emph{Locating all angles.}
Chen, Li, Xia, Zhao and Zheng~\cite{Chen} treat root isolation for
mixed trigonometric polynomials with rational coefficients. Here
the coefficients may be real, and we assume exact comparisons.
Test $\pi$ and $2\pi$ separately. On each of $(0,\pi)$ and
$(\pi,2\pi)$ put $y=\tan(\phi/2)$. Clearing nonvanishing denominators
in $\mathcal R(\phi)=0$ gives
\[
 \sum_{j=0}^d b_j(y)\phi^j=0,\qquad
 b_j\in\R[y],\qquad b_d\not\equiv0 .
\]
Since $\phi$ is $2\arctan y$ or $2\arctan y+2\pi$, the left side
belongs to the class of exp--log--arctan functions studied by
Strzebo\'nski~\cite{Strzebonski}. We use derivative recursion here
with $\phi$ as the variable. A nonzero polynomial in $y,\phi$ cannot
vanish identically on any subinterval after substitution. Otherwise meromorphic continuation and evaluation at
$\phi+2k\pi$ for all integers $k$ would give a polynomial with
infinitely many roots for every fixed finite $y$, forcing all $b_j$
to vanish.

For $d=0$ solve the polynomial in $y$ and invert the tangent on the
chosen interval. For $d>0$ test the zeros of $b_d(y)$ separately and
divide by $b_d(y)$ on each complementary interval. In the resulting
monic polynomial in $\phi$, differentiation lowers the leading term
to $d\phi^{d-1}$. For each remaining term we have
\[
 \frac{d}{d\phi}\bigl(q_j(y)\phi^j\bigr)=
 \frac{1+y^2}{2}q_j'(y)\phi^j+j q_j(y)\phi^{j-1},\qquad
 q_j=b_j/b_d,\quad j<d .
\]
Thus clearing denominators leaves degree at most $d-1$ in $\phi$.
The derivative cannot vanish identically, since subtracting a
constant from the monic expression leaves degree $d>0$ before
substitution. Recursion gives all critical points. Test these points
themselves to include multiple roots. On each remaining interval the expression is strictly
monotone, and its one-sided limits decide whether there is an interior
root. These limits follow from local Laurent expansions, since the
functions involved are meromorphic. Testing each resulting angle in
\eqref{eq:gram} completes the proof.
\end{proof}

The test uses exact equality, in particular when $C+P=1$.
Rounded coefficients need not determine on which side of the boundary
the pair lies. For an attainable pair with $z\ne0$, rotating the vectors
for any minimizing triple as above gives the directions needed in
Section~\ref{sec:energy} to construct a function. If $m,z$ are
linearly independent, the two equations \eqref{eq:parameters}
determine $n,w$ uniquely for each triple, since their coefficient
matrix must then be invertible. For $C+P=1$ this gives a finite
list of functions by Theorem~\ref{thm:full}. For dependent vectors
a single triple can allow a full circle of directions, as at $U=0$, $W=1+(L/\pi)I$
in Section~\ref{sec:boundary}.

To see why one must test $D=0$, fix orthogonal imaginary units
$I,J$ and consider
\[
 L=\pi,\qquad U=\tfrac12 I,\qquad
 W=1-\tfrac{\pi}{4}+\tfrac34 I+\tfrac{\sqrt3}{2}J .
\]
Here $a=C=\sigma=0$, $m=I/2$ and $z=3I/8+\sqrt3 J/4$.
These values lie on the circle of Proposition~\ref{prop:circle}.
At $\phi=\pi$ we have $D=0$. Solving \eqref{eq:gram} and
recovering the directions gives
\[
 u=\tfrac14,\qquad r=\tfrac34,\qquad Q=\tfrac3{16},
 \qquad B=\tfrac12,\quad n=I,\quad w=-\tfrac{\sqrt3}{2}J .
\]
Here $Q$ fixes the sign of $B$, and $n,w$ follow from
\eqref{eq:parameters}. The cost is one, and \eqref{eq:sufficient}
gives $P=1$. No other angle can certify membership here.
Indeed, any tuple of cost at most one must minimize, and $\sigma=0$
fixes $f=0$. By the equality case in Proposition~\ref{prop:circle}
its velocity $p$ turns once about $I$ with nonzero transverse speed.
Thus $|p''|/|p'|=2\pi$, while \eqref{eq:velocity} gives $2\phi$
for the same ratio.
Replacing $J$ by $-J$ gives another such pair. Deleting the $J$ term
altogether gives their unattainable midpoint.

\section*{\raggedright Declaration of generative AI and AI-assisted\\
technologies in the manuscript preparation process}

\quad\, Chatgpt-6-Pro was used to assist in the development and verification of mathematical arguments in Sections 6 and 8.

In Section 6, this assistance included the variational analysis of the minimum energy problem, the derivation of the cancellation between the mixed area term and the transverse covariance, and the construction of unit directions realizing the prescribed coefficients.

In Section 8, this assisted in developing and checking the elimination argument based on the Gram matrix and the resultant, as well as the recursive procedure for locating all candidate angles and handling degenerate cases.

Chatgpt-6-Pro was also used to prepare and run Python code for the numerical checks in Section 4.3. These calculations used rational interval arithmetic and explicit Taylor remainder bounds to verify the reported numerical values of \(x_*\), \(L_*\), and \(K_2^{\mathbb H}\). The sharp bound and the uniqueness of the maximizing parameter are established analytically, independently of these calculations.

During the same period, the authors used \mbox{ChatGPT-6-luna} to assist
with the literature search, the verification of references and the revision
of the exposition.

Both authors directed the use of these tools, reviewed their suggestions,
verified the mathematical arguments, calculations and references, and
reviewed the final text. They take full responsibility for the accuracy,
integrity and originality of the manuscript.

\section*{Declarations}
\noindent\textit{Funding.} This work was supported by the National Natural
Science Foundation of China (Grant No.~12571090).

\smallskip\noindent\textit{Competing interests.} The authors declares no
competing interests.

\smallskip\noindent\textit{Data availability.} no datasets were generated or analysed during the current study.

\clearpage
\begingroup
\small\raggedright

\endgroup

\begin{thebibliography}{99}
\setlength{\itemsep}{3pt plus 1pt minus 1pt}

\bibitem{ACKS}
Daniel Alpay, Fabrizio Colombo, David P. Kimsey and Irene Sabadini,
\emph{Wiener algebra for the quaternions},
Mediterr. J. Math. \textbf{13} (2016), no.~5, 2463--2482.
\DOI{10.1007/s00009-015-0634-z}.

\bibitem{ACS}
Daniel Alpay, Fabrizio Colombo and Irene Sabadini,
\emph{Pontryagin-de Branges--Rovnyak spaces of slice hyperholomorphic
functions}, J. Anal. Math. \textbf{121} (2013), no.~1, 87--125.
\DOI{10.1007/s11854-013-0028-8}.

\bibitem{Bao}
Zhenhang Bao,
\emph{Riemannian geometry of the free step-two Carnot group},
Chin. Ann. Math. Ser. B (2026), published online March 31, 22 pp.
\DOI{10.1007/s11401-026-0034-7}.

\bibitem{BGG}
Richard Beals, Bernard Gaveau and Peter C. Greiner,
\emph{Hamilton--Jacobi theory and the heat kernel on Heisenberg groups},
J. Math. Pures Appl. (9) \textbf{79} (2000), no.~7, 633--689.
\DOI{10.1016/S0021-7824(00)00169-0}.

\bibitem{Bolotnikov}
Vladimir Bolotnikov,
\emph{On the Carath\'eodory--Schur interpolation problem over quaternions},
Adv. Oper. Theory \textbf{9} (2024), no.~2, Paper No.~30, 53 pp.
\DOI{10.1007/s43036-024-00329-6}.

\bibitem{KTChen}
Kuo-Tsai Chen,
\emph{Iterated integrals of differential forms and loop space homology},
Ann. of Math. (2) \textbf{97} (1973), no.~2, 217--246.
\DOI{10.2307/1970846}.

\bibitem{Chen}
Rizeng Chen, Haokun Li, Bican Xia, Tianqi Zhao and Tao Zheng,
\emph{Isolating all the real roots of a mixed trigonometric-polynomial},
J. Symbolic Comput. \textbf{121} (2024), 102250.
\DOI{10.1016/j.jsc.2023.102250}.

\bibitem{CL}
Ilya Chevyrev and Terry Lyons,
\emph{Characteristic functions of measures on geometric rough paths},
Ann. Probab. \textbf{44} (2016), no.~6, 4049--4082.
\DOI{10.1214/15-AOP1068}.

\bibitem{Galperin}
I.~M. Gal'perin,
\emph{Some estimates for functions bounded in the unit circle},
Uspekhi Mat. Nauk \textbf{20} (1965), no.~1(121), 197--202 (Russian).

\bibitem{GSS}
Graziano Gentili, Simon Salamon and Caterina Stoppato,
\emph{Twistor transforms of quaternionic functions and orthogonal
complex structures},
J. Eur. Math. Soc. \textbf{16} (2014), no.~11, 2323--2353.
\DOI{10.4171/JEMS/488}.

\bibitem{GSt}
Graziano Gentili and Caterina Stoppato,
\emph{Zeros of regular functions and polynomials of a quaternionic variable},
Michigan Math. J. \textbf{56} (2008), no.~3, 655--667.
\DOI{10.1307/mmj/1231770366}.

\bibitem{GentiliStruppa}
Graziano Gentili and Daniele C. Struppa,
\emph{A new theory of regular functions of a quaternionic variable},
Adv. Math. \textbf{216} (2007), no.~1, 279--301.
\DOI{10.1016/j.aim.2007.05.010}.

\bibitem{HL}
Pei-Chu Hu and Yongzhi Luan,
\emph{Quaternionic value distribution theory and logarithmic derivatives},
preprint, arXiv:2612.00993v1 (2026).
\DOI{10.48550/arXiv.2612.00993}.

\bibitem{HSZ}
J.~A. Hummel, Stephen Scheinberg and Lawrence Zalcman,
\emph{A coefficient problem for bounded nonvanishing functions},
J. Anal. Math. \textbf{31} (1977), no.~1, 169--190.
\DOI{10.1007/BF02813302}.

\bibitem{Hurwitz}
Adolf Hurwitz,
\emph{Sur quelques applications g\'eom\'etriques des s\'eries de Fourier},
Ann. Sci. \'Ecole Norm. Sup. (3) \textbf{19} (1902), 357--408.
\DOI{10.24033/asens.514}.

\bibitem{Krzyz2001}
Jan Krzy\.z, \emph{A coefficient problem for bounded non-vanishing
functions}, in \emph{Funktionentheorie} (February 11--17, 2001),
Mathematisches Forschungsinstitut Oberwolfach,
\href{https://publications.mfo.de/bitstream/handle/mfo/2643/Report_01_06.pdf?isAllowed=y&sequence=1}{Report No.~06/2001, p.~12}.

\bibitem{Li}
Hong-Quan Li,
\emph{The Carnot--Carath\'eodory distance on $2$-step groups},
preprint, arXiv:2112.07822v1 (2021).
\DOI{10.48550/arXiv.2112.07822}.

\bibitem{LiMaoZhang}
Hong-Quan Li, Sheng-Chen Mao and Ye Zhang,
\emph{Heat kernel asymptotics on the free step-two Carnot group with
$3$ generators}, preprint, arXiv:2312.15168v1 (2023).
\DOI{10.48550/arXiv.2312.15168}.

\bibitem{LiZhang}
Hong-Quan Li and Ye Zhang,
\emph{Sub-Riemannian geometry on some step-two Carnot groups},
preprint, arXiv:2102.09860v1 (2021).
\DOI{10.48550/arXiv.2102.09860}.

\bibitem{MSUV}
Mar\'ia J. Mart\'in, Eric T. Sawyer, Ignacio Uriarte-Tuero and Dragan Vukoti\'c,
\emph{The Krzy\.z conjecture revisited},
Adv. Math. \textbf{273} (2015), 716--745.
\DOI{10.1016/j.aim.2014.12.031}.

\bibitem{Mira}
Mira, \emph{The Krzy\.z coefficient conjecture via an inverse phase},
Hexagon preprint 2612.01694v1 (2026).
\url{https://hexagonmath.org/pdf/2612.01694v1} (accessed December 20, 2026).

\bibitem{MM}
Annamaria Montanari and Daniele Morbidelli,
\emph{On the subRiemannian cut locus in a model of free two-step
Carnot group}, Calc. Var. Partial Differential Equations
\textbf{56} (2017), no.~2, Paper No.~36, 26 pp.
\DOI{10.1007/s00526-017-1149-1}.

\bibitem{PfefferSeigalSturmfels}
Max Pfeffer, Anna Seigal and Bernd Sturmfels,
\emph{Learning paths from signature tensors},
SIAM J. Matrix Anal. Appl. \textbf{40} (2019), no.~2, 394--416.
\DOI{10.1137/18M1212331}.

\bibitem{Potapov}
V.~P. Potapov,
\emph{The multiplicative structure of $J$-contractive matrix functions},
Trudy Moskov. Mat. Obshch. \textbf{4} (1955), 125--236 (Russian).

\bibitem{Proceedings}
\emph{Proceedings of the Fourth Conference on Analytic Functions
(\L\'od\'z, September 1--7, 1966)},
Ann. Polon. Math. \textbf{20} (1968), no.~3, 279--325, esp. p.~314.
\DOI{10.4064/ap-20-3-279-325}.

\bibitem{RZ}
Guangbin Ren and Xin Zhao,
\emph{Koebe domains in the quaternionic ball and a coefficient body
for zero-free maps}, submitted.

\bibitem{Roos}
Joris Roos,
\emph{Inner-outer factorization of analytic matrix-valued functions},
Master's thesis, University of Bonn, 2014. Preprint, arXiv:2412.12172v1 (2024).
\DOI{10.48550/arXiv.2412.12172}.

\bibitem{Strzebonski}
Adam Strzebo\'nski,
\emph{Real root isolation for exp--log--arctan functions},
J. Symbolic Comput. \textbf{47} (2012), no.~3, 282--314.
\DOI{10.1016/j.jsc.2011.11.004}.

\bibitem{Stupin}
D.~L. Stupin,
\emph{The Krzyz conjecture and convex univalent functions},
Zh. Srednevolzh. Mat. Obshch. \textbf{27} (2025), no.~1, 81--96 (Russian).
\DOI{10.15507/2079-6900.27.202501.81-96}.

\bibitem{Zhang}
Teng Zhang,
\emph{A quantitative full degree theorem and a proof of the Krzy\.z
conjecture}, preprint, arXiv:2612.21364v2 (2026).
\DOI{10.48550/arXiv.2612.21364}.

\end{thebibliography}
\end{document}